\documentclass[journal, twoside, web]{ieeecolor}
\usepackage{generic}
\usepackage{cite}
\usepackage{amsmath,amssymb,amsfonts}
\usepackage{algorithmic}
\usepackage{graphicx}
\usepackage{algorithm,algorithmic}
\usepackage{hyperref}
\hypersetup{hidelinks=true}
\usepackage{textcomp}
\def\BibTeX{{\rm B\kern-.05em{\sc i\kern-.025em b}\kern-.08em
		T\kern-.1667em\lower.7ex\hbox{E}\kern-.125emX}}
\usepackage{subcaption}
\usepackage{amsmath}
\usepackage{amssymb}
\usepackage[abbrev]{amsrefs}
\usepackage{hyperref}

\usepackage{todonotes}

\usepackage{float} 

\usepackage{tikz}

\usepackage{geometry}
\usepackage{multirow}

\newtheorem{theorem}{Theorem}
\newtheorem{proposition}[theorem]{Proposition}%

\newtheorem{remark}{Remark}%

\numberwithin{equation}{section}

\newcommand{\grad}{\nabla}

\newcommand{\di}{\partial}

\newcommand{\si}{\sigma}

\newcommand{\g}{\gamma}
\newcommand{\al}{\alpha}

\newcommand{\Rb}{\mathbb{R}}

\newcommand{\Ga}{\Gamma}

\renewcommand{\l}{\lambda} 

\newcommand{\abs}[1]{\ensuremath{\left\lvert#1\right\rvert}}
\newcommand{\norm}[1]{\ensuremath{\bigl\lVert#1\bigr\rVert}}
\newcommand{\sbr}[1]{\left[#1\right]}
\newcommand{\Set}[1]{\left\{#1\right\}}

\newcommand{\md}[6]{\ensuremath{
		\ifinner
		\tfrac{\partial{^{#2}}#1}{\partial{#3^{#4}}\partial{#5^{#6}}}
		\else
		\tfrac{\partial{^{#2}}#1}{\partial{#3^{#4}}\partial{#5^{#6}}}
		\fi
}}
\newcommand{\del}[1]{\left(#1\right)}
\newcommand{\thmref}[1]{Theorem~\ref{#1}}

\newcommand{\secref}[1]{Section~\ref{#1}}

\newcommand{\propref}[1]{Proposition~\ref{#1}}

\newcommand{\figref}[1]{Figure~\ref{#1}}

\usepackage[normalem]{ulem}
\usepackage{soul}
\setstcolor{blue}

\definecolor{green}{rgb}{0.0, 0.5, 0.5}

\definecolor{lgray}{gray}{0.9}
\definecolor{llgray}{gray}{0.95}
\definecolor{lllgray}{gray}{0.975}

\newcommand{\cL}{\mathcal{L}}
 
\newcommand{\nc}{\newcommand}

\nc{\h}{\delta}
\nc{\G}{\Gamma}
\nc{\et}{\eta} 
\nc{\gam}{\gamma}
\nc{\ka}{\kappa}
\nc{\lam}{\lambda}
\nc{\Lam}{\Lambda}

\nc{\ta}{\tau}
\nc{\w}{\omega}
\nc{\io}{\iota}
\nc{\s}{\sigma}
\nc{\vphi}{\varphi}

\nc{\e}{\epsilon}

\renewcommand{\k}{\kappa}

\nc{\ran}{\rangle}
\nc{\lan}{\langle}

\nc{\bfone}{{\bf 1}}
\nc{\1}{{\bf 1}}

\nc{\dd}{\mathrm{d}}

\newcommand{\tabref}[1]{Table~\ref{#1}}

\newcommand{\DETAILS}[1]{}

\newcommand{\x}{\mathbf{x}}

\newcommand{\Norm}[1]{{\left\vert\kern-0.25ex\left\vert\kern-0.25ex\left\vert #1 
		\right\vert\kern-0.25ex\right\vert\kern-0.25ex\right\vert}}

\newcommand{\A}{\mathcal{A}}

\begin{document}
	\title{Solving arbitrarily high-dimensional nonlinear filtering problem in real time 	via mean-field approximation}
\author{Jingxuan Zhang, Zeju Sun \IEEEmembership{Member , IEEE}, Yuewen Chen, and Shing-Tung Yau
	\thanks{The work of Jingxuan Zhang was supported by the National Natural
		Science Foundation of China Grant 12401602.}
		\thanks{The work of Zeju Sun was supported by the National Natural
			Science Foundation of China Grant 12601003 and 123B2020.}
	\thanks{Jingxuan Zhang and Shing-Tung Yau are with the Yau Mathematical
		Sciences Center, Tsinghua University, Beijing, China, and the Beijing
		Institute of Mathematical Sciences and Applications, Beijing, China. (e-mail: jingxuan@tsinghua.edu.cn, styau@tsinghua.edu.cn)}
	\thanks{Zeju Sun is with the Beijing Institute of Mathematical Sciences
		and Applications, Beijing, China. (e-mail: sunzeju@bimsa.cn)}
	\thanks{Yuewen Chen is with the Yau Mathematical Sciences Center,
		Tsinghua University, Beijing, China. (e-mail: yuewen\_chern@tsinghua.edu.cn)}
	\thanks{Corresponding Author: Jingxuan Zhang. }}
	
	\maketitle
	
	\begin{abstract}
		Solving high-dimensional nonlinear filtering (NLF) problem is a challenging task due to the curse of dimensionality. This paper introduces a numerical algorithm capable of solving   arbitrarily high-dimensional NLF problems in real time by employing the online and offline method introduced by Yau and Yau and iteratively applying the mean-field approximation. First, with a time-discretization procedure, the NLF problems are reformulated using the Yau-Yau method as a sequence of local Cauchy problems of the forward Kolmogorov equation (FKE) on small time intervals. Next, under suitable structural assumptions, solutions to the FKE on each time interval are successively approximated by tensor products of solutions to an explicit low-dimensional effective equation, in the spirit of mean-field approximation for stochastic particle systems. Explicit error estimates are obtained in terms of the relative entropy between the exact solution to FKE and the approximate mean-field solution.  Numerical results with examples including the cubic sensor problem and the Kuramoto model have verified the advantage of the proposed algorithm over existing numerical methods in  dimensions up to $10000$. The proposed algorithm opens up new possibilities in a wide range of applications that involve estimation of high-dimensional system state process from noisy observations, by providing a  real-time solver to NLF problems that is immune from the curse of dimensionality.
	\end{abstract}
	

	\section{Introduction}


Nonlinear filtering (NLF) problems are ubiquitous in a variety of applications in robotics,
financial engineering,   signal processing, and many related fields. In practice, solving NLF problems requires making accurate estimates of the value of an underlying stochastic process based on noisy observation data in real time. This task has been exceedingly challenging for numerical implementation especially in high dimension, since the computational complexity of traditional approaches typically scales exponentially as the dimensions of the system and observation states increase. 

In recent years, a series of novel techniques based on the on- and offline method popularized by Yau and Yau (\cite{YY}) has shown remarkable
success in solving high-dimensional NLF problems (see, e.g., \cite{CSTY,WLYZ}).
The central idea of the Yau-Yau method is to reformulate an NLF problem as a sequence of local Cauchy problems for the forward Kolmogorov equation (FKE).
The present article extends the power of the Yau-Yau algorithm to arbitrarily high-dimensional NLF problems by developing a strategy for solving the associated FKE via mean-field approximation, which is called the  mean-field based Yau-Yau filter (MFYYF).
The MFYYF features a mesh-free approach that relies on neither Monte Carlo simulation nor function basis approximation for the FKE. As a result, the computational complexity of the proposed algorithm in principle does not scale with the dimension.	

To fix ideas, let $N,\,M,\,R$ be positive integers with $N$ large. Consider the $N$-dimensional NLF problem based on the signal observation model 
\begin{align}\label{11}
	\begin{cases}
		dX(t) =f(t, X(t)) dt +g(t, X(t))dV(t),\\
		dY(t)=h(t, X(t)) dt+dW(t).
	\end{cases}
\end{align}
Here, for $t\ge0$,  $X(t)\in\Rb^N$ is the system state process and $Y(t)\in\Rb^M$ is the observation process. $f$,  $h$, $g$ are functions on $\Rb^N$ with values in $\Rb^N$,  $\Rb^M$, and $N\times R$ real matrices,  resp.
$V(t)$ and $W(t)$ are $R$- and $M$-dimensional Brownian motions, satisfying $E[dV(t)dV(t)^T]=Q(t)dt$ and $E[dW(t)dW(t)^T]=S(t)dt$ for some positive-definite matrices $Q(t)\,, S(t)$ of dimensions $R\times R$, $M\times M$, resp. 

In an NLF problem, one seeks to  determine the conditional probability distribution of the system state $X(t)$, given a realization of the observation process $\Set{Y(s),\,0\le s\le t}$. For an introduction and background, as well as classical methods for solving \eqref{11} via the particle filter (PF),  see \cite{YCJ+a,  BC} and the references therein. 
Note in passing that	the classical approach based on PF is hard to  implement in real time  {for high dimensional cases because of particle degeneracy.}

Utilizing a time-discretization procedure, Yau and Yau \cite{YYa} proposed an efficient computational method (generalized to time-varying systems of the form \eqref{11} in \cite{LY}) that provides a real-time solution to the NLF problem by splitting up {the stochastic partial differential equation satisfied by the unnormalized conditional distribution of } \eqref{11} into a sequence of local Cauchy problems for the FKE
%
\begin{align}
	\label{12}
	\di_t u=\del{\cL-\frac12 h^TS^{-1}h} u, 
\end{align}
where $u=u(t,\cdot)$ corresponds to the $N$-dimensional joint distribution of $X(t)$ (up to normalization) and $\cL$ is the second-order linear differential operator
\begin{align}\label{Ldef}
	\mathcal{L}u =\frac{1}{2}\sum_{i,j=1}^{N}\frac{\partial^2}{\partial x_i\partial x_j}
	\big( (gQg^T)_{ij}u\big) - \sum_{i=1}^{N}\frac{\partial}{\partial x_i} (f_i u),
\end{align}
with the coefficients  as in \eqref{11}.

The key idea of the Yau-Yau algorithm is to decouple observation history  when  solving for the conditional distribution of  the system state.  
Instead of dealing directly with the equation governing the evolution of the conditional distribution of $X(t)$ given $\Set{Y(s),\,0\le s\le t}$, the algorithm updates the observation history only at the end points of a sequence of time-discretized intervals through an explicit invertible transformation (see \eqref{trans} below). This procedure makes it possible to complete the computationally expensive task of solving \eqref{12} offline, thereby improving the performance of numerical computation of \eqref{11}.
See \cite{YCJ+a}*{Sect.~7} for a comprehensive review of the method.

For practical implementation of the Yau-Yau algorithm, one needs a fast numerical scheme for solving the FKE locally in time. Luo and Yau \cite{LYb, LYa} proposed a Hermite spectral method that provides approximate solutions to the FKE (as well as more general parabolic equations) in a certain finite-dimensional function space spanned by generalized Hermite functions.
Dong-Luo-Yau \cite{DLY} and Sun-Yau \cite{SY} extended this approach by using
Legendre-Galerkin and Hermite-Galerkin spectral methods, respectively; see also \cite{SJY}. 

While the aforementioned methods have proved to yield efficient and accurate solutions to NLF problems in low dimension (say $N=1,\,2$), their computational complexity  typically scales exponentially with the system dimension $N$, as they rely on building approximate solutions using polynomials  or other
basis functions. This setback is generally known as the  curse of dimensionality (CoD).
Owing to the CoD,  numerical computation poses a significant challenge for practical implementation of the Yau-Yau algorithm for NLF problems in high dimension.

To overcome this challenge, Yueh-Lin-Yau \cite{YLY,YLYa}  investigated an efficient and stable numerical scheme for solving the FKE via the quasi-implicit Euler method  with the discrete sine transform. Wang et al. \cite{WLYZ} employed the proper orthogonal decomposition method to construct a problem-dependent basis in order to isolate a suitable low-dimensional subspace for constructing approximate solutions to the FKE. 
Li et al. \cite{LWYZ} studied a dimension reduction scheme based on a tensor train decomposition method. These approaches can handle medium-high dimensional NLF problems (say $3\le N\le 6$).

Turning to very high-dimensional problems  (say $N\ge 100$), Chen et al. \cite{CSTY} recently introduced a
uniform framework 
to construct approximate solutions to FKE  with an orthonormal basis,  $\Set{\phi_\ell}_{\ell=1}^L$, which depends on the coefficients in FKE and has size  $L$ bounded from above by an explicit polynomial function of $N$. 
The evolution of the coordinate coefficients with respect to the basis $\Set{\phi_\ell}_{\ell=1}^L$ is governed by a discrete open dynamical system of dimension $L$, and the latter is solved via recursive neural networks. 
This recent advance shows that the Yau-Yau algorithm can tackle high-dimensional NLF problems with polynomially growing complexity.

Yau and Niu recently proposed an improved Yau-Yau filtering framework that fundamentally breaks the curse of dimensionality \cite{yau2025improved}. By combining quasi-Monte Carlo low-discrepancy sampling, an offline-online update mechanism, high-order multiscale kernel approximation, and fully log-domain likelihood computation with CPU/GPU parallelism, their method provides rigorous error guarantees and scales real-time nonlinear filtering to state spaces of up to 1000 dimensions, yielding high-accuracy estimates within seconds in strongly nonlinear scenarios.

The aim of this paper is to investigate a novel numerical scheme, the MFYYF, capable of solving  NLF problems in arbitrarily high dimension  by integrating the Yau-Yau algorithm  with the  mean-field approximation. Under a suitable structural assumption on the coefficients $f$ and  $h$ in the FKE \eqref{12} , which essentially says that each component of the system state experiences a homogeneous, order $1$ interaction (see \eqref{fCond} for the precise statement),   a low-dimensional self-consistent effective equation of parabolic type is derived.  Approximate solutions to the FKE are then constructed from the solution to the corresponding effective equation. While the trade-off here is that the effective equation is generally nonlinear, the dimension of the effective equation does not grow as $N$ increases.  Solving low-dimensional parabolic equations locally in time is rather standard, and efficient algorithms are readily available.

The main contributions of this article are as follows:

\begin{enumerate}
	\item A novel strategy for solving FKE via mean-field approximation is presented, which is not based on building approximate solutions using  polynomials  or other 	basis functions. Therefore, the computational cost for constructing the approximate solution is completely independent of the dimension of the system state. 
	Combined with the Yau-Yau algorithm, the proposed algorithm can in principle treat arbitrarily high-dimensional NLF problems. 
	
	\item A quantitative error estimate is rigorously analyzed, and an explicit upper bound is obtained on the relative entropy between the exact and approximate solutions to FKE, which implies a  corresponding $L^1$-estimate  on the approximation error of the order $O(N^{-1/2})$.
	
	\item The proposed method is applied to concrete high-dimensional models arising from microbiology and unmanned vehicle control. The effectiveness of the proposed strategy is validated by multiple sets of numerical experiments, supporting practical enhancement compared to classical methods. 
\end{enumerate}


This paper is organized as follows:     \secref{secM} contains an overview
of the setup of the Yau-Yau algorithm and the basic ideas of mean-field approximation. 
In \secref{sec3}, after a brief summary, the  MFYYF algorithm for solving FKE via mean field is presented. 
\secref{sec4}   contains quantitative error estimates on the mean-field approximation for FKE.
\secref{sec5} gives a detailed description of the  numerical
experiments conducted to  demonstrate the accuracy and efficiency of the MFYYF. 
In \secref{sec6},  the conclusion is drawn from the preceding sections.

	\section{Preliminaries}\label{secM}

	This section is devoted to a brief overview of the Yau-Yau algorithm in NLF problem (\cite{YY,LY}) and the basic ideas  of the mean-field approximation (\cite{JW,Szn,Mel}).  
	
	The following notations are used in the remainder of this paper. 
	Fix $d\ge1$.  Let $\Gamma$ be either $\mathbb R^d$ or the flat torus $\mathbb T^d$.
	Each variable $x_i$ ranges in $\Gamma$, and we write
	$\x=(x_1,\ldots,x_N)\in\Gamma^N$; the same convention is used for other related variables.

	\subsection{Yau-Yau algorithm}\label{sec21}

	Consider the time-invariant signal with mean-field observation model 
	\begin{align}
		\label{NLF1}
		\begin{cases}
			dX(t) =f(X(t)) dt +dV(t), \\
			dY(t)=h(X(t),\gamma(t)) dt+dW(t), \\
			X(0)=X^0,\quad Y(0)=0,
		\end{cases}
	\end{align}
	defined in the filtered probability space $(\Omega,\mathcal{F},\{\mathcal{F}_{t}\}_{t=0}^{T}, P)$
	where $X, V$ are taken to be $Nd$-dimensional processes for some fixed large $N$ and a relatively small $d$; $Y, W$ are $n$-dimensional processes for some $n\le N$, and  $V,\,W$ are given by the standard Brownian motions with independent components; $\gamma(t)$ is an auxiliary stochastic process that captures additional randomness in the observation mechanism through its influence on the observation function \(h\).{Throughout this paper, the auxiliary stochastic process $\gamma(t)$ is assumed to be pathwise smooth in time $t$.} On each discretization interval, $\g$ is held fixed and suppressed from notation\footnote{In practice, observations arrive at discrete times; therefore, only the values of $\gamma(t)$ at these time-discretization steps are informative, and smooth trajectories of $\gamma(t)$ can be reconstructed by interpolation.}. 
	We assume that   $V(t), \gamma(t), W(t),$ and $X(0)$ are mutually independent. 
	See \cite{LY} for extension to general time-varying systems, {in which the drift term $f$ in the state equation can also be explicitly dependent on time $t$}.  
	
	Let $t\ge0$, $\x=(x_1,\cdots,x_N)^{\top}\in\Rb^{Nd}$, with each $x_i=(x_i^1,\cdots,x_i^d)^{\top}\in \Rb^d$, and 	denote by $p(t,\x)$ the conditional probability distribution of $X(t)$,  given the observations
	$\Set{Y(s):0 \le s \le  t}$. By standard theory (see e.g.~\cite{YCJ+a}), 
	$p(t,\x)$ can be obtained by normalizing the solution $\si(t,\x)$ to the Duncan–Mortensen–Zakai
	(DMZ) equation
	\begin{align}
		\begin{cases}
			d \sigma(t, \x)=& \cL \si(t,\x) dt+\sum_{i=1}^{n} h_i(\x) \sigma(t, \x) dY_i(t), \\
			\sigma(0, \cdot)=&\sigma^0,
		\end{cases}\label{DMZ}
	\end{align}
	where $\si^0\in L^1(\Rb^{Nd})$ is the joint distribution of $X^0$ and,  according to \eqref{Ldef}, the operator $\cL$ is given by
	\begin{align}
		\label{Ldef'}
		\cL u= \frac{1}{2}\sum_{i =1}^{N}\sum_{k=1}^d \frac{\partial^2}{\partial (x_i^k)^2 } u - \sum_{i=1}^{N}\sum_{k=1}^d \frac{\partial}{\partial x_i^k} (f_i^k u). 
	\end{align}
	{Following  \cite{DM}, we introduce the transformation
	\begin{align}
		\label{trans}
		\rho(t, \x)=\exp \left(-h^{\top}(t,\x)Y(t)\right) \sigma(t, \x),
	\end{align}
	which leads, together with \eqref{DMZ}, to the so-called pathwise robust DMZ equation with stochastic coefficients,
	\begin{align}
		\label{RDMZ}
		\begin{cases}
			&\frac{\partial }{\partial t}\rho(t, \x)   + \frac{\partial h^{\top}(t,\x)}{\partial t} Y(t)\rho(t,\x)
			\\
			&= \exp\big(-h^{\top}(t,\x)Y(t) \big)\\
			&\quad\times\big(\mathcal{L}-\frac{1}{2}\abs{h}^2\big)\big(\exp\big(h^{\top}(t,\x)Y(t) \big) \rho(t,\x)\big),\\
			&	\rho(0,\cdot)=  \sigma^0 .
		\end{cases}
	\end{align}}
	Here and below, $\abs{\cdot}$ denotes the Euclidean norm.

	The goal now is to solve the robust DMZ equation \eqref{RDMZ} on a given time interval $[0,T]$ for some  $T>0$. To this end, the key observation in the Yau-Yau algorithm \cite{YY,LY} is that accurate approximate solution to \eqref{RDMZ} can be obtained by patching together the solutions to a sequence of {equations with observation coefficients frozen} on a discretization of $[0,T]$. Specifically, fix a partition $0=\tau^0<\ldots<\tau^L=T$ and let  $\Set{y^\ell\in\Rb^n,\,\ell=1,\ldots,L}$ be a sequence of realization of the  observation state process $Y(t)$ at  $t= \tau^\ell$. For simplicity, we take  $\tau^\ell = \ell \Delta t$ for some fixed small $\Delta t>0$.   Consider the {observation-frozen} equations associated to \eqref{RDMZ} on each time interval $[\tau^{\ell-1},\tau^{\ell}]$ for $\ell=1,\ldots,L$: 
	{
	\begin{align}
		\label{36}
		\begin{cases}
			&\frac{\partial }{\partial t}\rho(t, \x)  + \frac{\partial h^{\top}(t,\x)}{\partial t} y^{\ell-1}\rho(t,\x)
			\\
			&= \exp\big(-h^{\top}(t,\x)y^{\ell-1} \big)\\
			&\quad\times\big(\mathcal{L}-\frac{1}{2}\abs{h}^2\big)\big(\exp\big({h}^{\top}(t,\x)y^{\ell-1} \big) \rho(t, \x)\big),\\
			&{\rho}^1(0, \cdot )= \sigma^0 ,\\
			&\rho^\ell\left(\tau^{\ell-1}, \cdot \right)=  \rho^{\ell-1}\left(\tau^{\ell-1}, \cdot\right),\quad \ell=2,\ldots,L.
		\end{cases}
	\end{align}	}
	It is shown in \cite{YY} that $\sum_{\ell}\1_{[\tau^{\ell-1},\tau^\ell]}(t)\rho^\ell(\x,t)\to \rho$, both pointwise and in $L^2$, as the time-discretization interval $\Delta t\to0$. In the meanwhile, with another exponential transformation {on each interval $[\tau^{\ell-1},\tau^{\ell}]$:
	\begin{align}
		\label{}
		\rho^\ell(t, \x)=\exp \left(-h^{\top}(t,\x)y^{\ell-1} \right) {u}^{\ell}(t, \x),
	\end{align}
	the resulting function $u^{\ell}$ satisfies the forward Kolmogorov equation on  $ [\tau^{\ell-1}, \tau^\ell]$: 
	\begin{align}
		\label{FKE-1}
		\di_t u^{\ell} = \del{ \cL-\frac12\abs{h}^2 } u^{\ell} ,
	\end{align}
	with initial condition
	\begin{align}
		\label{28}
		\begin{cases}
			&{u}^1(0, \cdot)= \sigma^0  \\
			&{u}^\ell\left(\tau^{\ell-1}, \cdot \right)= \exp \left(h^T(\tau^{\ell-1},\x)\left(y ^{\ell-1}-y ^{\ell-2}\right)\right)\\
			&\quad \times {u}^{\ell-1}\left(\tau^{\ell-1}, \cdot\right), \quad 2\le \ell \le L.
		\end{cases} 
	\end{align}}
	
	Compared with   \eqref{DMZ}, eq.~\eqref{FKE-1} is now independent of the observation state data, and therefore can be computed offline. The dependence on  $Y(t)$   enters through the initial conditions \eqref{28}  and only needs to be updated at each discrete time $\tau^\ell$.

	In summary, the Yau-Yau algorithm provides a time-discretization procedure that splits the task of solving the NLF problem \eqref{NLF1} into a sequence of online update for initial states and offline computations for the Cauchy problem associated to the FKE, \eqref{FKE-1}--\eqref{28}. Hence, the subsequent sections will focus on developing efficient algorithms for the latter offline computation task.

	\subsection{Mean-field approximation}\label{sec22}
	This section is devoted to a brief introduction to the mean-field approximation method, originating from the kinetic theory of interacting particle systems. See  \cite{JW,Szn, Mel,CD} for more detailed reviews.
	
	At the microscopic level, a typical first-order stochastic system consisting of $N$ 
	$d$-dimensional `particles' (or more general degrees of freedom) with two-body interaction is given by
	\begin{align}
		\label{SDE}
		dX_i= \frac1N \sum_{j=1}^NK_i(X_i,X_j)dt + dV_i,\quad i=1,\ldots,N.
	\end{align}
	Here $K_i:\Gamma \times \Gamma\to\Rb^d,\,1\le i\le N$ is the  `force'  between the $i$-th particle with each of the rest, and the prefactor $\frac1N$ corresponds to the schematic mean-field scaling that keeps the total force  experienced by each particle to order $1$. The $V_i$'s are independent standard Brownian motions. 
	
	By It\^o's formula,  	the evolution of the joint probability distribution of $
	X(t)=(X_1(t),\ldots,X_N(t)) $   is governed by  the Liouville equation  
	\begin{align}
		\label{LE}
		\di_t u_N(t, \x)+    \frac1N \sum_{i,j=1}^N \sum_{k=1}^d  \di_{\x_i^k} &\sbr{K_i(x_i, x_j)u_N(t, \x)} \notag\\&=	\frac12 \sum_{i=1}^N\sum_{k=1}^d \di_{\x_i^k}^2  u_N(t, \x),
	\end{align}
where $\x = (\x_1,\cdots,\x_{N})^{\top}\in\Rb^{Nd}$ and $\x_i = (x_{i}^1,\cdots,x_i^d)\in\Rb^d$ for each $i=1,\cdots,N$. 

	In realistic physical settings, the size of $N$ typical exceeds $10^{20}$, effectively making detailed kinetic descriptions impossible to implement in numerical computations. In many modern industrial applications, the system size $N$ typically ranges from $10^2$ to $10^4$, also making it practically infeasible to directly track all components and necessitating strategies that monitor only a small fraction of the system. Therefore, one seeks to reduce the computational complexity by deriving from \eqref{SDE} a description of the collective dynamics of the system 
	at a larger length scale, under the assumption that a macroscopic fraction of the particles occupies the same state. 
	Specifically, one seeks to approximate $u_N(t,\x)$ by $\prod_{i=1}^N v(t,\x_i)$, where $v$ is some $d$-dimensional `mean-field' state, describing the average probability distribution of a typical particle in the original $N$-body system.  
	
	To fix ideas, suppose at $t=0$ all components of the system state $X^0$ are i.i.d.. Then the 
	the initial condition for the corresponding Liouville's equation \eqref{LE} is fully factorized as
	\begin{align}
		\label{fac0}
		u_N(0,\x)= \prod_{i=1}^Nv^0(\x_i),
	\end{align}
	for some $v^0\in L^1(\Rb^d)$.
	Due to the interaction terms, eq.~\eqref{fac0} cannot  preserve exactly for $t>0$  under evolution \eqref{LE}. However, with the scaling $\frac1N$  in \eqref{LE}, the total interaction affecting each degree of freedom can be approximated by an effective mean-field potential  for large $N$.
	Thus, as $N\to\infty$, one can still show that the solution $u_N(t,\cdot)$ of \eqref{FKE}  remains approximately factorized  on a given time interval, i.e., for $T>0$ and  sufficiently large  $N$,
	\begin{align}
		\label{facT'}
		u_{N}(t,\x ) \approx \prod_{i=1}^Nv(t,\x_i),\quad t\in[0,T]. 
	\end{align}
	
	
	If \eqref{facT'} holds exactly, then plugging the factorization ansatz back to \eqref{LE} shows  
	the total interaction experienced at $x$  can be approximated, for large $N$, by some effective self-interaction, leading to the  \textit{mean-field equation} that governs the $d$-dimensional effective distribution $v(t,\cdot)\in L^1(\Rb^d)$:
	\begin{equation}
		\begin{aligned} 
		\di_t v(t,x)   &+ \sum_{k=1}^d \di_{x^k}\Big[ v(t,x) \Bigl(\int K(x,y)v(t,y) dy\Bigr)   \Bigr] =  \\
		& \frac12 \sum_{k=1}^d \di_{x^k}^2 v(t,x) .
		\end{aligned} 
	\end{equation}
	A large body of literature is devoted to making this heuristic argument rigorous. As expected, one needs to impose some structural assumptions on $K_i$, which typically falls into one the following categories:

	\textbf{Homogeneous (see reviews in \cite{JW,Szn,Mel}).} $K_i(x_i,x_j)\equiv   K(x_i,x_j)$ for some fixed profile $K$ satisfying suitable regularity assumption. 
	
	\textbf{Weighted (\cite{FHM}). } $K_i(x_i,x_j)=\l_i K(x_i-x_j)$, where $\l_1,\ldots,\l_N$ are random variables  measuring the strength of interaction  and  identically follow some time-independent  probability distribution.

	\textbf{Heterogeneous (\cite{DJL,LD}). } Here the interaction profile is fixed, but the particles are labeled and each $X_i$, $1\le i \le N$, only interacts with particles with smaller ordinal numbers, i.e., $(X_1,\ldots, X_i)$.

	However, the existing theory of mean-field approximation is not immediately applicable to eq.~\eqref{FKE}, due to the presence of zeroth order term in  FKE (which amounts to a branching/killing process in the background). We will discuss how to overcome this issue in the next section.

	\section{Proposed algorithm}\label{sec3}
	In this section, we 	  introduce the proposed algorithm for solving   FKE via mean-field approximation.   We first give a heuristic derivation of the $d$-dimensional effective equation from the $Nd$-dimensional FKE \eqref{FKE} in \secref{sec23}. This allows us to present in \secref{secAlgo}   our algorithm, the MFYYF, capable of solving arbitrarily high dimensional with computational complexity increasing only linearly with the dimension.
	Rigorous error estimates, deferred to \secref{sec4},   justify the algorithm proposed in this section. 
	
	\subsection{Evolution equations in the mean-field regime}\label{sec23}

	To connect the mean-field theory with the FKE \eqref{FKE-1}, 	we impose the following homogeneity condition on the drift term of the state equation in \eqref{NLF1}:
	\begin{itemize}
		\item   
		For a given $K:\Gamma\times\Gamma\to\mathbb R^d$ and each $i=1,\ldots,N$, 
		\begin{align}
			\label{fCond}
			f_i(\x) = \frac1N\sum_{j=1}^NK(x_i, x_j).
		\end{align}
	\end{itemize}
	We consider the following two assumptions on the observation function in \eqref{NLF1}, referred to as the macro- and meso-cases.
	\begin{itemize}
		\item Macro-case: For a given $\tilde h  :\Gamma \to \mathbb R^{n}$, with $n\ll N$ , the observation function $h:\Ga^N\to \Rb^n$ is given by
		\begin{equation}\label{hCond}
			h(\x)= \frac{1}{N}\sum_{i=1}^{N}\tilde h (x_i).
		\end{equation} 
		\item Meso-case: For a given $\tilde{h}:\Gamma\to\mathbb{R}^n$, let $\gamma(t)=(\gamma_1(t),\ldots,\gamma_N(t))\in\{0,1\}^N$ be an indicator stochastic process of observed particles. At each time $t\in[0,T]$, the observed particles are selected according to simple random sampling without replacement, with a fixed sample size $m=\lfloor\alpha N\rfloor$, where $0<\alpha<1$ is a fixed observation proportion. The observation function $h_\gamma:\Ga^N \to\mathbb{R}^{Nn}$ is thus defined by
		\begin{equation}\label{hCond2}
		h_\gamma(t,\mathbf{x})=
		\big(\gamma_1(t)\tilde{h}(\x_1),\ldots,\gamma_N(t)\tilde{h}(\x_N)\big).
		\end{equation}
	\end{itemize}

	Condition \eqref{fCond} says that each component is governed by the same pairwise interaction law through an empirical average over all components.
	Condition \eqref{hCond} means the observation depends on the average behavior of all components of the state process and Condition \eqref{hCond2} implies at each time, a fixed (but maybe small) proportion $\alpha$ of the particles can be observed, or at least partially observed.  
	
	For $f,\,h$ of the form \eqref{fCond}--\eqref{hCond}, the FKE \eqref{FKE-1} in Yau-Yau algorithm becomes
	\begin{align}
		\label{uEq}
		\di_t u_N(t,\x)=L_N(t)u_N(t,\x),
	\end{align} where
	\begin{equation}
		\label{FKE}
		\begin{aligned} 
		L_N(t)= & \sum_{i=1}^{N}\Bigl( \frac{1}{2}\Delta_{\x_i}- \frac1N\sum_{j=1}^N \nabla_{\x_i}\cdot\sbr{K(\x_i,\x_j)(\cdot)} \Bigr) \\ & -\frac{1}{2}\left|\frac{1}{N}\sum_{i=1}^{N}\tilde{h}(\x_{i})\right|^{2}.
		\end{aligned} 
	\end{equation}
	Given $i$, as the number of the microscopic constituents $N$ tends to infinity, the total action on the $i$-th degree of freedom is approximated by
	\begin{equation}
		\label{Li}
		\begin{aligned} 
		L_{x_i}(t)= & \frac12\Delta_{x_i} -\nabla_{x_i}\cdot\left[\left(\int_{\Gamma}K(x_i,y)\mu_N(y)\,dy\right)(\cdot)\right]  ,\\
		& i=1,\cdots,N,
		\end{aligned} 
	\end{equation}
	where, for $\delta(\cdot)$ denoting the Dirac measure,
	\begin{align}
		\label{muNdef}
		\mu_N(y)= 
		\frac 1N \sum_{i=1}^N \delta(y -x_i)
	\end{align}
	is  a realization of  the empirical measure at $\x=(x_1,\ldots,x_N)\in\Gamma^N$.
	
	In \secref{sec4}, we show that
	the $L^1$-normalized solution to   \eqref{uEq} is approximated by 
	\begin{equation}
		\label{eq:3.8}
		v_{N}(t,\x):= \prod_{i=1}^{N}v(t, x_{i}),
	\end{equation}
	where $v(t,x)$ solves the  mean-field equation, 
	\begin{align}
		\label{MFE}
		\di_t v (t,x)  +\nabla_x\cdot&\sbr{v(t,x){\int_{\Gamma} K(x,y)v(t,y)\,dy}}\notag \\
		&= \frac12 \Delta_x v(t,x).
	\end{align}
	
	For $f,\,h$ of the form \eqref{fCond}, \eqref{hCond2}, the operator $L_N(t)$ in Yau-Yau algorithm becomes
	\begin{equation} 
		\label{FKE2}
		\begin{aligned}
			L_N(t)= & \sum_{i=1}^{N}\Bigl( \frac{1}{2}\Delta_{x_i}- \frac1N\sum_{j=1}^N \nabla_{x_i}\cdot\sbr{K(\x_i,\x_j)(\cdot)} \Bigr) \\
			& -\frac{1}{2}\sum_{i=1}^{N}\gamma_{i}(t)\left|\tilde{h}(\x_{i})\right|^{2}.
		\end{aligned}
		\end{equation} 
		Given $i$, as the number of the microscopic constituents $N$ tends to infinity and the proportion $\alpha$ of observed particles is fixed, the total action on the $i$-th degree of freedom is approximated by
		\begin{equation}
			\label{Li2}
			\begin{aligned} 
			L_{x_i}(t)= & \frac12\Delta_{x_i} -\nabla_{x_i}\cdot\left[\left(\int_{\Gamma}K(\x_i,y)\mu_N(y)\,dy\right)(\cdot)\right] \\
			&- \frac{\alpha}{2}|\tilde{h}(\x_{i})|^2 ,\quad  i=1,\cdots,N,
			\end{aligned} 
		\end{equation}
		In \secref{sec4}, we show that
		the $L^1$-normalized solution to   \eqref{uEq} is approximated by 
		\begin{equation}
			\label{eq:3.12}
			v_{N}(t,\x):= \prod_{i=1}^{N}v(t, x_{i}),
		\end{equation}
		where $v(t,x)$ solves the  normalized mean-field equation, 
		\begin{align}
			\label{MFE1}
	\partial_t v& +\nabla_x\cdot\left[
v(t,x)\int_\Gamma K(x,y)v(t,y)\,dy\right]
={}\frac12\Delta_xv
\notag\\
&+\frac{\alpha}{2}\left[
\int_\Gamma|\tilde h(y)|^2v(t,y)\,dy
-|\tilde h(x)|^2\right]v.
	\end{align}
	
	{ 
	\subsection{Mean-field approximation of the exponential transformation}
	Given a partition $0=\tau^0 <\cdots <\tau^L = T$ of the time interval $[0,T]$, in order to recursively compute the evolution equations \eqref{MFE} or \eqref{MFE1} over different time interval $[\tau^{\ell-1},\tau^\ell]$, the exponential transformation of the initial condition in \eqref{28} is either rewritten as or approximated by a tensorial expression as \eqref{eq:3.8} and \eqref{eq:3.12}. 
	
	For the macro case \eqref{fCond} and \eqref{hCond}, at the beginning $t = \tau^{\ell-1}$ of each time interval $[\tau^{\ell-1},\tau^{\ell}]$ ($\ell > 1$), the exponential transformation \eqref{28} is rewritten as
\begin{equation}
	\begin{aligned}
		&v_{N}^{\ell}(\tau^{\ell-1},x) \\
		&= \prod_{i=1}^{N}\biggl[\exp\biggl(\frac{1}{N}(y^{\ell-1} - y^{\ell-2})^{\top}\tilde{h}(\x_i)\biggr) \\
		&\qquad\qquad \times v^{\ell-1}(\tau^{\ell-1},\x_i)\biggr],
	\end{aligned}
\end{equation}
	with $v^{\ell-1}(\tau^{\ell-1},\cdot)$ the solution of \eqref{MFE} in $[\tau^{\ell-2},\tau^{\ell-1}]$.
	
	For the meso case \eqref{fCond} and \eqref{hCond}, as the exponential transformation does not preserve the tensorial structure,   we make a mean-field approximation of the initial condition update \eqref{28} at the beginning of each time interval $[\tau^{\ell-1},\tau^{\ell}]$ with $\ell > 1$, using the weighted average of the exponential transformation to update the initial condition. Specifically,  at each time $t = \tau^{\ell-1}$, we set 
	\begin{equation}
		\begin{aligned} 
			v^{\ell-1}(\x_i) =& \exp\left(\left(\frac{1}{N}\sum_{j=1}^{\lfloor\alpha N\rfloor}(y_{j}^{\ell-1} - y^{\ell-2})^{\top}\right)\tilde{h}(\x_i)\right) \\
			&\times v^{\ell-1}(\tau^{\ell-1},\x_i),
		\end{aligned} 
	\end{equation}
	where $v^{\ell-1}(\tau^{\ell-1},\cdot)$ is the solution of \eqref{MFE1} in $[\tau^{\ell-2},\tau^{\ell-1}]$, and define the approximate initial condition
	\begin{equation}\label{316}
		v_{N}^{\ell}(\tau^{\ell-1},\x) = \prod_{i=1}^{N}v^{\ell-1}(\x_i)
	\end{equation}
	for the iteration in the time interval $[\tau^{\ell-1},\tau^{\ell}]$. Since \eqref{316} is of the desired tensorial expression, computation using the mean-field evolution equation \eqref{MFE1} can be performed recursively in $[\tau^{\ell-1},\tau^{\ell}]$. }
	
	\subsection{The MFYYF algorithm}\label{secAlgo}
	
	We are now ready to state the MFYYF algorithm for solving NLF problem \eqref{NLF1} via mean-field approximation. 
	The main novelty of the proposed algorithm is to avoid approximating solution to FKE  directly in any function basis. Instead, as in \secref{sec23}, we solve the $d$-dimensional mean-field equation, eq.~\eqref{MFE}, and   use   solutions to \eqref{MFE}  to  construct approximate solutions to \eqref{uEq}.
	
	Clearly, the computational cost for solving the MFE \eqref{MFE} does not scale with $N$. 
	While the trade-off here is that the  MFE has (nonlocal) nonlinearity, for practical implementations, thanks to the time-discretization from the Yau-Yau algorithm, one only needs a sequence of local-in-time solutions to MFE on  very short intervals, and the numerical computation for MFE can be performed offline.

	In this way, the detailed implementation of the Mean-Field Yau-Yau algorithm is illustrated in Algorithm \ref{alg:OfflineStageTT}-\ref{alg:OnlineStageTT}. 
	
	\begin{algorithm}[htbp]
		\caption{Online algorithm (Yau-Yau)}  \label{alg:OfflineStageTT}
		\begin{algorithmic}[1]
			\STATE \textbf{Initialization:} Let $T, \Delta t>0$, and $0=\tau^0<\ldots<\tau^L=T$.  Let $Y(0)=y ^0=0$. Fix a probability distribution $v^0\in L^1(\Gamma)$ and let $  v_N^1(0,\x)=\prod_{i=1}^Nv^0(x_i)$, with $\x = (x_{1},\cdots,x_{N})\in\Gamma^N$ and $x_i\in\Gamma$.

			\FOR{$\ell=1\to L$}	
				\STATE Given initial condition $$v_N^{\ell}(\tau^{\ell-1},\x)=\prod_{i=1}^N   v^{\ell-1}(\x_i),$$ compute by \textbf{Algorithm 2}, the $L^1$-normalized approximate solution to FKE,  $$v_N^{\ell} (\tau^{\ell} , \x)= \prod_{i=1}^N v^{\ell}(\tau^{\ell},\x_i).$$ 
				
				\STATE  Incorporate the new observation data $y^{\ell}\in\Rb^n$ at $t=\tau^{\ell}$. 
				
				For the macro case \eqref{hCond}, set
				\begin{equation}
					v_{N}^{\ell+1}(\tau^{\ell},\x) = \prod_{i=1}^{N}v^{\ell}(\x_i),
				\end{equation}
				with
				\begin{equation}
					\label{vIni}
					\footnotesize
					\begin{aligned} 
						&v^{\ell}(\x_i) \\
						&=
						\frac{
							\exp\left(\frac{1}{N}(y^{\ell}-y^{\ell-1})^{\top}\tilde{h}(\x_i)\right)
							v^{\ell}(\tau^{\ell},\x_i)
						}{
							\int_{\Gamma^N}
							\exp\left(\frac{1}{N}(y^{\ell}-y^{\ell-1})^{\top}\tilde{h}(\mathbf z_i)\right)
							v^{\ell}(\tau^{\ell},\mathbf z_i)\,d\mathbf z_i
						},\\ & i=1,\cdots,N. 
					\end{aligned} 
				\end{equation}
				For the meso case \eqref{hCond2} with observation proportion $\alpha$, set
				\begin{equation}
					v_{N}^{\ell+1}(\tau^{\ell},\x) = \prod_{i=1}^{N}v^{\ell}(\x_i),
				\end{equation}
				with
				\begin{equation}
					\label{vIni1}
					\begin{aligned} 
						v^{\ell}(\x_i)
						&=
						\frac{H(\x_i) v^{\ell}(\tau^{\ell},\x_{i})
						}{
							\int_{\Gamma^N}
							H(\mathbf z_i) v^{\ell}(\tau^{\ell},\mathbf z_{i})\,d\mathbf z_i
						},\ i=1,\cdots,N. \\
						H(\x_i) &\triangleq \exp\left(\left(\frac{1}{N}\sum_{j=1}^{\lfloor\alpha N\rfloor} (y_{j}^{\ell} - y_{j}^{\ell-1})^{\top}\right)\tilde{h}(\x_{i})\right) 
					\end{aligned}
				\end{equation}
			\STATE Compute relevant statistics using $  v_N^{\ell+1}(\tau^{\ell},\x)$ as the normalized approximate filtering density at time $\tau^{\ell}$.
			\ENDFOR

		\end{algorithmic}
	\end{algorithm}

	\begin{algorithm}[htbp]
		\caption{Propagation algorithm (mean-field approximation)}  \label{alg:OnlineStageTT}
		\begin{algorithmic}[1]
			\STATE \textbf{Initialization:} Let $\ell\in\Set{1,\ldots,L}$ and let $$v_N^{\ell}(\tau^{\ell-1},\x)=\prod_{i=1}^N   v^{\ell-1}(x_i)$$ be as in \textbf{Algorithm 1}.
			
			\STATE Given initial condition $v^{\ell}(\tau^{\ell-1},x)=v^{\ell-1}(x)$, compute the solution $ v^{\ell}(\tau^{\ell},x) $ to the mean-field equation \eqref{MFE} (resp.~\eqref{MFE1}) in the macro-case (resp.~meso case).

			\STATE Compute 
			\begin{align}
				\label{vNDef}
				v_N^{\ell} (\tau^{\ell} , \x)= \prod_{i=1}^N  v^{\ell}(\tau^{\ell},x_i) ,
			\end{align} 
			
			\end{algorithmic}
		\end{algorithm}

		\begin{remark}[Offline stage]
			The mean-field approximation enters in the offline computation stage.  Since solving \eqref{MFE} locally in time  is only a $d$-dimensional problem,
			the offline stage in principle has the same order of computational cost for arbitrary large $N$, making the proposed algorithm applicable to arbitrarily high dimensional NLF problems. 
		\end{remark}
		
		\begin{remark}[Computation of statistics]
			By definition \eqref{vNDef}, the normalized approximate solution $v_N$ amounts to the joint distribution  of $N$ i.i.d.~random variables with probability density $\bar v$. Hence, 
			to calculate a $k$-particle statistic with   $1\le k\le N$, it suffices to integrate  against $ v ^{\otimes k}$. 
		\end{remark}

		\section{Quantitative error estimate}\label{sec4}
		In this section, we prove the validity of mean-field approximation used in the algorithm from \secref{secAlgo}.

		We begin by recalling the following notations.
		Fix $d\ge1$ and let $\Gamma$ be either $\mathbb R^d$ or the flat torus $\mathbb T^d$.
		Each variable $x_i$ ranges in $\Gamma$, and we write
		$\mathbf x=(x_1,\ldots,x_N)\in\Gamma^N$.
		For probability distributions $f_k$ and $g_k$ on $\Gamma^k$, define the $k$-particle relative entropy
		\begin{align}
			\label{REdef}
			H_k(f_k\vert g_k)=\frac1k\int_{\Gamma^k} f_k\log(\frac{f_k}{g_k}).
		\end{align}
		For a distribution on $f_N$ on $\Ga^N$,  $f_N^{(k)}$ denotes the associated $k$-marginal distribution on $\Ga^k$.
		Finally, we write $\bar f=f/\int f$ for  non-zero, non-negative $f\in L^1$.

\subsection{Error estimate in the macro-case}

We show below that
there exists $C>0$ independent of the time-discretization scale $\tau$ and total particle number $N$, such that 
\begin{align}
	\norm{\bar u_N^{(k)}(t)-[v(t)]^{\otimes k}}_{L^1(\Rb^k)}\le CN^{-1/2},
\end{align}
where $u_{N}$ solves the macroscopic FKE with generator given by \eqref{FKE}, and  $v$ solves the macroscopic mean-field equation   \eqref{MFE}.

Let $\bar u_N$ solve  the normalized FKE \eqref{FKE},
\begin{align}
	\partial_t&\bar u_N
	={}\frac12\sum_{i=1}^N\Delta_{x_i}\bar u_N
	\notag \\
	&-\sum_{i=1}^N\nabla_{x_i}\cdot\left[
	\left(\frac1N\sum_{j=1}^NK(x_i,x_j)\right)\bar u_N\right]\notag\\
	&+\left[
	\frac12\int_{\Gamma^N}|h(\mathbf y)|^2
	\bar u_N(t,\mathbf y)\,d\mathbf y
	-\frac12|h(\mathbf x)|^2\right]\bar u_N,             \label{normalizedFKE} 
\end{align}
Next,  let $v$ be a solution to the MFE \eqref{MFE} and write
$v_N=v^{\otimes N}$.  Then $v_N$ solves
\begin{align}
	\partial_t v_N
	={}&\frac12\sum_{i=1}^N\Delta_{x_i} v_N \notag \\
	&-\sum_{i=1}^N\nabla_{x_i}\cdot\left[
	\left(\int_{\Gamma}K(x_i,y) v(y)\,dy\right) v_N
	\right].                                           \label{tensorMFE}
\end{align}

Our main result is the following.

\begin{theorem}\label{thmMain}
	Let $\tau>0$. Assume there exist $\kappa,\beta>0$ such that for $t\in[0,\tau]$, 
	\begin{align}
		&	\norm{K}_{L^\infty(\Gamma\times\Gamma;\Rb^d)}\le\kappa,\notag\\
		&\frac12 
			\int_{\Gamma^N}|h(\mathbf y)|^2\max\del{\bar u_N(t,\mathbf y),\, v_N(t,\mathbf y)}\,d\mathbf y
		\le\beta.             \label{coeffCond}
	\end{align}
	Then, for  $
	c =\beta
	+8d(\log 3)\kappa^2,$
	and all $t\in[0,\tau]$, there holds
	\begin{align}
		H_N(\bar u_N(t)\mid v_N(t))
		\le e^{c \tau}\left(
		H_N(\bar u_N(0)\mid v_N(0))+\frac1N\right).
		\label{mainEst}
	\end{align}
\end{theorem}

\begin{remark}[Well-posedness]
	The existence and uniqueness of   non-negative weak solution to FKE are discussed in details in \cite{LY,YYb}. In particular, in \cite{LY},  the well-posedness of \eqref{FKE} is proved  for smooth $f,\,h$ with  polynomial growth.  Local well-posedness for the corresponding nonlinear effective equation \eqref{MFE} follows from standard fixed-point  argument and the parabolic maximum principle. 
\end{remark}

\begin{remark}[Conditions on $h$]
	{For typical NLF problems,  $\tilde h$ is either bounded, or given by a polynomial in $x$.}  In either case, the condition on $h$ amounts to finite moment bounds for FKE \eqref{FKE} and MFE \eqref{MFE}, which are well studied  and hold for $v_0$ with sufficient decay (see e.g. \cite{YYb}). 
\end{remark}

Before proving \thmref{thmMain}, we first illustrate the consequence of the relative entropy bound \eqref{mainEst} on the approximation error. 
\begin{theorem}
	\label{thm2}
	Let \eqref{mainEst} hold. 
	Assume  $\bar u_N(0)= v_N(0)$.  Then,
	for $1\le k\le N$,  
	\begin{align}
		\label{errorEst}
		\norm{\bar u_N^{(k)}(t)-[v(t)]^{\otimes k}}_{L^1(\Ga^k)}\le \sqrt{2k}e^{c\tau /2} N^{-1/2}.
	\end{align}
\end{theorem}
\begin{proof}
	Using estimate \eqref{mainEst}, together with  the entropy identities  $H_N(\bar u_N(0)\mid v_N(0))=0$ for $\bar u_N (0) = v_N(0)$,
	\begin{align}
		\label{48}
		H_k(\bar u_{N}^{(k)}\vert \bar v^{\otimes k})\le H_N(\bar u_N\vert \bar v^{\otimes N}),\quad 1\le k\le N ,
	\end{align}
	and the  Csisz\'ar-Kullback-Pinsker inequality (see e.g.~\cite[Lem.~2.5 (i)]{Tsy})
	$$\norm{f_k-g_k}_{L^1(\Ga^k)}\le \sqrt{2k H_k(f_k\vert g_k)},$$
	we arrive at \eqref{errorEst}.
\end{proof}
Put differently, for large $N$, the solution  $u_N$ to  \eqref{FKE}  remains approximately factorized  on a given time interval, up to an error of the order $O(N^{-1/2})$ in $L^1$. This justifies the validity of the mean-field approximation of  FKE \eqref{FKE}, with coefficients satisfying \eqref{fCond}--\eqref{hCond}, by the effective MFE \eqref{MFE}.

\begin{proof}[Proof of \thmref{thmMain}]
	1. Fix $\bar u_N,\,v_N$ as in \thmref{thmMain} and write
	\[
	H_N=H_N(\bar u_N\mid v_N),\quad z=\frac{\bar u_N}{v_N}.
	\]
	Differentiating $H_N$, using
	\eqref{normalizedFKE}--\eqref{tensorMFE}, and integrating by parts, we obtain
	\begin{align}
		\frac{d}{dt}H_N
		={}&A+B,                                               \label{Hidentity}\\
		A={}&\frac1{2N}\int_{\Gamma^N}\bar u_N\log z \notag \\
	&\times	\left(
		\int_{\Gamma^N}|h(\mathbf y)|^2
		\bar u_N(t,\mathbf y)\,d\mathbf y
		- |h(\mathbf x)|^2\right)d\mathbf x,             \label{Adef}\\
		B={}&-\frac1{2N}\sum_{i=1}^N\int_{\Gamma^N}\bar u_N
		\left|\nabla_{x_i}\log z\right|^2d\mathbf x
		\notag \\
		& +\frac1N\sum_{i=1}^N\int_{\Gamma^N}\bar u_ND_i\cdot
		\nabla_{x_i}\log z\,d\mathbf x,                        \label{Bdef}\\
		D_i(\mathbf x)={}&\frac1N\sum_{j=1}^NK(x_i,x_j)
		-\int_{\Gamma}K(x_i,y)v(y)\,dy.                       \label{Ddef}
	\end{align}
	
	2. \textbf{Bound for $A$.}
	Writing $\bar u_N\log z=v_Nz\log z $ and using
	$-z\log z\le e^{-1}$, we obtain 
	\begin{align}
		\A
		&{}=
			\frac{H_N}{2}\int_{\Gamma^N}|h(\mathbf y)|^2
			\bar u_N(t,\mathbf y)\,d\mathbf y
			\notag \\
			&-\frac1{2N}\int_{\Gamma^N}|h(\mathbf x)|^2
			v_N(t,\mathbf x)z\log z\,d\mathbf x\notag\\
		&{}\le
			\frac{H_N}{2}\int_{\Gamma^N}|h(\mathbf y)|^2
			\bar u_N(t,\mathbf y)\,d\mathbf y\notag \\
			&+\frac1{2eN}\int_{\Gamma^N}|h(\mathbf x)|^2
			v_N(t,\mathbf x)\,d\mathbf x.                         \label{Aest1}
	\end{align}
	By \eqref{coeffCond}, it follows that
	\begin{align}
		A
		&\le
		\beta\left(
		H_N+\frac1N\right).                \label{Abound}
	\end{align}
	
	3. \textbf{Bound for $B$.}
	Young's inequality gives
	\[
	D_i\cdot\nabla_{x_i}\log z
	\le\frac12\left|\nabla_{x_i}\log z\right|^2
	+\frac12|D_i|^2.
	\]
	Substitution into \eqref{Bdef} yields
	\begin{align}
		B
		&\le\frac1{2N}\int_{\Gamma^N}\bar u_N
		\sum_{i=1}^N|D_i|^2d\mathbf x.                       \label{Best1}
	\end{align}
	Below, we bound the r.h.s.~of \eqref{Best1}.
	
	First, 	for some $\lambda>0$ to be determined later, we use  Jensen's inequality to obtain
	\begin{align*}
		& \lambda\int_{\Gamma^N}\bar u_N|D_i|^2d\mathbf x
		-NH_N \\
		=&\int_{\Gamma^N}\bar u_N
		\log\left(\frac{v_N}{\bar u_N}e^{\lambda|D_i|^2}\right)d\mathbf x\\
		\le&\log\int_{\Gamma^N}v_Ne^{\lambda|D_i|^2}\,d\mathbf x.
	\end{align*}
	Rearranging this gives
	\begin{align}
		\int_{\Gamma^N}\bar u_N|D_i|^2d\mathbf x
		&\le\frac1\lambda\left(
		NH_N
		+\log\int_{\Gamma^N}v_Ne^{\lambda|D_i|^2}\,d\mathbf x
		\right).                                             \label{JE}
	\end{align}
	
	Next, we estimate the term 
	\begin{align}\label{Fdef}
		F_i:=\int_{\Gamma^N}v_Ne^{\lambda|D_i|^2}\,d\mathbf x,
	\end{align}
	appearing in the r.h.s.~of \eqref{JE}.
	Suppose first that
	$N\ge2$. We start with the case $i=1$.  Fix $x_1$ and write
	\begin{align*} 
	& D_1=\sum_{j=1}^Ng_j, \\
	& g_j:=\frac1N\left(
	K(x_1,x_j)-\int_{\Gamma}K(x_1,y)v(y)\,dy
	\right).
	\end{align*}
	Write $D_1=(D_1^{(1)},\ldots,D_1^{(d)})$ and
	$g_j=(g_j^{(1)},\ldots,g_j^{(d)})$. For each
	$j=2,\ldots,N$ and $\ell=1,\ldots,d$, we have 
	\[
	\int_{\Gamma}g_j^{(\ell)}v(x_j)\,dx_j=0.
	\]
	Furthermore, the functions
	$g_2^{(\ell)},\ldots,g_N^{(\ell)}$ take values in   intervals
	of length at most $2\kappa/N$, and are independent w.r.t.~the product density
	$\prod_{j=2}^Nv(x_j)$.  Hence, Hoeffding's
	inequality \cite[Thm.~2]{Hoe} gives, for every $r\ge0$, the tail estimate
	\begin{align}\label{tailEst}
		&\int_{\{|D_1^{(\ell)}-g_1^{(\ell)}|\ge r\}}
		\prod_{j=2}^Nv(x_j)\,dx_2\cdots dx_N \notag \\
		&\le2\exp\left(-\frac{Nr^2}{2\kappa^2}\right).
	\end{align}
	Since $|D_1^{(\ell)}-g_1^{(\ell)}|\le2\kappa$, applying the identity
	\[
	e^{Nq^2/(8\kappa^2)}
	=
	1+\frac{N}{4\kappa^2}
	\int_0^{|q|}r e^{Nr^2/(8\kappa^2)}\,dr
	\]
	with $q=D_1^{(\ell)}-g_1^{(\ell)}$, and using the tail estimate \eqref{tailEst}, we find 
	\begin{align*}
		&\int_{\Gamma^{N-1}}
		\exp\left(
		\frac{N|D_1^{(\ell)}-g_1^{(\ell)}|^2}{8\kappa^2}
		\right)
		\prod_{j=2}^Nv(x_j)\,dx_2\cdots dx_N\\
		\le&1+\frac{N}{2\kappa^2}\int_0^\infty
		r\exp\left(-\frac{3Nr^2}{8\kappa^2}\right)dr
		=\frac53.
	\end{align*}
	By convexity of the exponential function,
	\begin{align*}
		&\exp\left(
		\frac{N|D_1-g_1|^2}{8d\kappa^2}
		\right)\le\frac1d\sum_{\ell=1}^d
		\exp\left(
		\frac{N|D_1^{(\ell)}-g_1^{(\ell)}|^2}{8\kappa^2}
		\right),
	\end{align*}
	and hence
	\begin{align}\label{15}
		&\int_{\Gamma^{N-1}}
		\exp\left(
		\frac{N|D_1-g_1|^2}{8d\kappa^2}
		\right)
		\prod_{j=2}^Nv(x_j)\,dx_2\cdots dx_N
		\le\frac53.
	\end{align}

	Now  choose 
	\begin{align}
		\label{lChoice}
		\lambda=\frac N{16d\kappa^2}.
	\end{align}
	Since $|g_1|\le2\kappa/N$, we have $
	\l \abs{D_1}^2
	\le\frac{N|D_1-g_1|^2}{8d\kappa^2}
	+\frac1{2dN}.$
	Plugging this into \eqref{Fdef} and then using \eqref{15}, we find  $
	F_1\le\frac53e^{1/(2dN)}<3.$
	Relabeling the variables in the argument above, we conclude that, for every $i=1,\ldots,N$, $
	F_i<3. $
	If $N=1$, then $|D_1|\le2\kappa$. Hence
	$F_1\le e^{1/(4d)}<3$ with $\l$ as in \eqref{lChoice}. Hence, the bound \eqref{JE} becomes
	\begin{align}\label{420}
		\int_{\Gamma^N}\bar u_N|D_i|^2d\mathbf x
		& 	\le\lambda^{-1}(NH_N+\log3).
	\end{align}

	Lastly,   summing \eqref{420} over $i$, with $\l$ as in \eqref{lChoice}, we arrive at
	\begin{align}
		B
		&\le8d\kappa^2\left(
		H_N+\frac{\log3}{N}\right).       \label{Bbound}
	\end{align}
	
	4. Combining \eqref{Hidentity}, \eqref{Abound}, and \eqref{Bbound}, we find
	\begin{align*}
		\frac{d}{dt}H_N
		&\le\left(\beta+8d\kappa^2\right)
		H_N
		+\frac1N\left(\beta+8d(\log3)\kappa^2\right).
	\end{align*}
	Applying Gronwall's inequality gives  \eqref{mainEst}, as desired.
\end{proof}

\subsection{Error estimate in the meso-case}\label{sec4Meso}
In this section, we establish the relative entropy estimate in the meso-case.

We recall that, for $\mathbf x=(x_1,\ldots,x_N)\in\Gamma^N$,
\begin{align}
	h_\gamma(\mathbf x)
	=\bigl(\gamma_1\tilde h(x_1),\ldots,\gamma_N\tilde h(x_N)\bigr),
	\qquad \tilde h:\Gamma\to\mathbb R^n,
	\label{mesoRandomObservation}
\end{align}
where $\gamma$ is uniformly distributed on
$\{\eta\in\{0,1\}^N:\sum_i\eta_i=m\}$, with
$m=\alpha N\in\mathbb N$ and $0<\alpha\le1$.
Thus $\mathbb E_\gamma\gamma_i=\alpha$. 
We show below that
there exists $C>0$  {such that, for sufficiently small $\tau>0$,} 
\begin{align}
	\mathbb E_\g\norm{\bar u_{N,\g}^{(k)}(t)-[v(t)]^{\otimes k}}_{L^1(\Gamma^k)}\le C(\tau + N^{-1/2}),
\end{align}
where $u_{N,\g}$ solves the mesoscopic FKE with generator given by \eqref{FKE2}, and  $v$ solves the normalized mesoscopic mean-field equation \eqref{MFE1}.

Indeed,  the $L^1$ normalization $\bar u_{N,\g}$ of $u_{N,\g}$  satisfies
\begin{align}
	& \partial_t\bar u_{N,\gamma}
	=\frac12\sum_{i=1}^N\Delta_{x_i}\bar u_{N,\gamma} \notag \\
	& -\sum_{i=1}^N\nabla_{x_i}\cdot\left[
	\left(\frac1N\sum_{j=1}^NK(x_i,x_j)\right)\bar u_{N,\gamma}\right]
	\notag\\
	&+\frac12\left[\int_{\Gamma^N}|h_\gamma(\mathbf y)|^2
	\bar u_{N,\gamma}(t,\mathbf y)\,d\mathbf y
	-|h_\gamma(\mathbf x)|^2\right]\bar u_{N,\gamma}.
	\label{mesoNormalizedFKE}
\end{align}
Next, 	let $v_{N,\gamma}=\prod_i v_{i,\gamma}$, where each $v_{i,\gamma}$ satisfies,  with common initial
condition $v^0$, 
\begin{align}
	\partial_tv_{i,\gamma}
	{}&+\nabla_x\cdot\left[v_{i,\gamma}(t,x)
	\frac1N\sum_{j=1}^N\int_\Gamma K(x,y)v_{j,\gamma}(t,y)\,dy\right] \notag \\
	&=\frac12\Delta_xv_{i,\gamma}
	\notag\\
	&+\frac{\gamma_i}{2}\left[
	\int_\Gamma|\tilde h(y)|^2v_{i,\gamma}(t,y)\,dy
	-|\tilde h(x)|^2\right]v_{i,\gamma}.
	\label{mesoMFE}
\end{align}

The main result of this section is the following:
\begin{theorem}\label{thmMesoEntropy}
	Let $\tau>0$.
	Assume there exist $\kappa,\beta>0$ such that for every  {realization} of $\gamma$ and $t\in[0,\tau]$, 
	\begin{align}
		&\norm{K}_{L^\infty(\Gamma\times\Gamma;\Rb^d)}\le\k, \notag 
		\\
		&\frac12	\int_{\Gamma^N}|h_\g(\mathbf y)|^2
		\bar u_{N,\g}(t,\mathbf y)\,d\mathbf y \le\beta.             \label{mesoEnergyCondition}
	\end{align}
	Then, with $c=\beta+8d(\log3)\kappa^2$, 
	\begin{align}
		\mathbb E_\gamma &H_N(\bar u_{N,\gamma}(t)\mid v_{N,\gamma}(t)) \notag \\
		& \le e^{ct}\left[
		\mathbb E_\gamma H_N(\bar u_{N,\gamma}(0)\mid v_{N,\gamma}(0))
		+\frac1N\right].
		\label{mesoMainEstimate}
	\end{align}
\end{theorem}

Again, before proving \thmref{thmMesoEntropy}, we first show its consequence on approximation error estimate.
{The exchangeability of $\gamma$ and the entropy identity \eqref{48} gives
	$\mathbb E_\gamma H_k(\bar u_{N,\gamma}^{(k)}\mid v_{N,\gamma}^{(k)})
	\le \mathbb E_\gamma H_N(\bar u_{N,\gamma}\mid v_{N,\gamma})$.}
Using \eqref{mesoMainEstimate},  {Jensen's inequality}, and the Csisz\'ar-Kullback-Pinsker inequality, the same proof as \thmref{thm2} gives 
\begin{theorem}
	\label{thm2'}
	Let \eqref{mesoMainEstimate} hold. 
	Assume  $\bar u_{N,\g}(0)=v_{N,\g}(0)$.   Then,
	for $1\le k\le N$,  
	\begin{align}
		\label{mesoErrorEst}
		\mathbb E_\g	\norm{\bar u_{N,\g}^{(k)}(t)-v_{N,\g}^{(k)}(t)}_{L^1(\Gamma^k)}\le \sqrt{2k}e^{c\tau /2} N^{-1/2}.
	\end{align}
\end{theorem}

\begin{proof}[Proof of \thmref{thmMesoEntropy}]
	1. Fix $\gamma$ and write
	$H_N=H_N(\bar u_{N,\gamma}\mid v_{N,\gamma})$ and
	$z=\bar u_{N,\gamma}/v_{N,\gamma}$.
	Differentiation and integration by parts give, as in \eqref{Hidentity},
	\begin{align}
		&\frac{d}{dt}H_N=A+B,
		\label{mesoEntropyIdentity}\\
		& A={}\frac1{2N}\int_{\Gamma^N}\bar u_{N,\g}\log z
		\left[\int_{\Gamma^N}|h_\gamma|^2\bar u_{N,\gamma}
		-|h_\gamma|^2\right]d\mathbf x\notag\\
		&{}+\frac1{2N}\int_{\Gamma^N}|h_\gamma|^2
			(\bar u_{N,\gamma}-v_{N,\gamma})\,d\mathbf x,
		\label{mesoAdef}\\
		&B={}-\frac1{2N}\sum_i\int_{\Gamma^N}\bar u_{N,\gamma}
		|\nabla_{x_i}\log z|^2\,d\mathbf x \notag \\
		& +\frac1N\sum_i\int_{\Gamma^N}\bar u_{N,\gamma}D_i\cdot
		\nabla_{x_i}\log z\,d\mathbf x,
		\label{mesoBdef}\\
		& D_i(\mathbf x)={}\frac1N\sum_{j=1}^N
		\left[K(x_i,x_j)-\int_\Gamma K(x_i,y)v_{j,\gamma}(t,y)\,dy\right].
		\label{mesoDdef}
	\end{align}
To bound $A$, we use the facts that	$\bar u_N\log z
	=v_N(z\log z-z+1)+(\bar u_N-v_N)$ and $\int_{\Gamma^N}\bar u_N=\int_{\Gamma^N}v_N=1$, to obtain the identities
	\begin{align*}
		H_N = &\frac1N 	\int_{\Gamma^N}v_N(z\log z-z+1)\,d\mathbf x,\\
		A= &\frac1{2N}\int_{\Gamma^N}v_N(z\log z-z+1) \notag \\
		& \times \left[
		\int_{\Gamma^N}|h(\mathbf y)|^2
		\bar u_N(t,\mathbf y)\,d\mathbf y
		-|h(\mathbf x)|^2\right]d\mathbf x\\
		&-\frac1{2N}\int_{\Gamma^N}
		(\bar u_N-v_N)|h(\mathbf x)|^2\,d\mathbf x.
	\end{align*}
	Since $z\log z-z+1\ge0$, we conclude  that
	\begin{align}\notag
		A\le \frac12	\int_{\Gamma^N}|h(\mathbf y)|^2
		\bar u_N(t,\mathbf y)\,d\mathbf y {H_N  }.
	\end{align}
	Invoking the assumption \eqref{coeffCond} to bound the prefactor  above gives,  we conclude that
	\begin{align}
		A
		&\le
		\beta 
		H_N .            
	\end{align}
	To bound $B$, we proceed exactly as in  Step~3 of the proof of \thmref{thmMain} for $B$, to obtain
	we estimate the r.h.s.~of \eqref{mesoEntropyIdentity} as 
	$$ 
	B\le8d\kappa^2\left(H_N+\frac{\log3}{N}\right).$$
	Combining the two bounds gives
	$\frac{d}{dt}H_N\le  c(H_N+1/N)$.
	Applying Gronwall's inequality for each $\gamma$ and then taking expectation proves
	\eqref{mesoMainEstimate}.
\end{proof}

For computational purposes, replacing the $\g_i$'s in \eqref{mesoMFE} by their mean $\alpha$ and using a common
density gives the normalized effective equation \eqref{MFE1}. 
With $v(0)=v^0$, the identity $\mathbb E_\gamma\gamma_i=\alpha$
gives $\mathbb E_\gamma[\partial_t v_{i,\gamma}(0)]=\partial_t v(0)$,
so \eqref{MFE1} and \eqref{mesoMFE} equations are expected agree on average to the first order in time. 
More precisely, we have:
\begin{proposition}\label{prop1}
	Assume that $K$ and $\tilde h$ are bounded. 
	Suppose that $\gamma\in\{0,1\}^N$ is exchangeable and
	$\mathbb E_\gamma\gamma_i=\alpha$. Then, for $1\le k\le N$ and $t\in[0,\tau]$,
	\begin{equation}\label{432}
		\mathbb E_\gamma
		\|v_{N,\gamma}^{(k)}(t)-[v(t)]^{\otimes k}\|_{L^1(\Gamma^k)}
		\le
		\frac{\|\tilde h\|_\infty^2}{4}\,
		t e^{Ct}\sqrt{k\alpha(1-\alpha)} ,
	\end{equation}
	where
	$C=\frac12\|K\|_\infty^2+
	\frac{\alpha}{4}\|\tilde h\|_\infty^2$. 
\end{proposition}
\begin{proof} 
	Set $H_i=\int_\Gamma v\log(v/v_{i,\gamma})\,dx$ and
	$H=\sum_{i=1}^NH_i$.
	Differentiation, integration by parts, and successively applying  Young's,  Pinsker's, and Cauchy--Schwarz
	inequalities give
	\begin{align}
		H'
		\le&
		\left(\|K\|_\infty^2+
		\frac{\alpha}{2}\|\tilde h\|_\infty^2\right)H
		+\frac{\|\tilde h\|_\infty^2}{2\sqrt2}
		\sum_{i=1}^N|\gamma_i-\alpha|\sqrt{H_i}\notag\\
		\le&
		2CH+
		\frac{\|\tilde h\|_\infty^2}{2\sqrt2}
		\left(\sum_{i=1}^N|\gamma_i-\alpha|^2\right)^{1/2}\sqrt H.
	\end{align}
	Since $H(0)=0$, integration of the inequality for $\sqrt H$ yields
	$H(t)\le
	\frac{\|\tilde h\|_\infty^4}{32}t^2e^{2Ct}
	\sum_{i=1}^N|\gamma_i-\alpha|^2$.	
	By product structure and exchangeability,
	$\mathbb E_\gamma\sum_{i=1}^kH_i
	=\frac{k}{N}\mathbb E_\gamma H$.
	Hence Pinsker's inequality and Jensen's inequality imply
	\begin{align*}
		\mathbb E_\gamma
		&\|v_N^{(k)}-v_{N,\gamma}^{(k)}\|_1
		\le
		\left(\frac{2k}{N}\mathbb E_\gamma H\right)^{1/2}\\
		&\le
		\frac{\|\tilde h\|_\infty^2}{4}t e^{Ct}
		\left(\frac{k}{N}
		\sum_{i=1}^N\mathbb E_\gamma|\gamma_i-\alpha|^2\right)^{1/2}\\
		&=
		\frac{\|\tilde h\|_\infty^2}{4}t e^{Ct}
		\sqrt{k\alpha(1-\alpha)}.
	\end{align*}
	
\end{proof}

Combining \thmref{thm2'} and \propref{prop1}, we conclude that
\begin{theorem}
	\label{thm2''}
	Let $K$ and $\tilde h$ be bounded and  $\bar u_{N,\g}(0)=v_{N,\g}(0)$.   Then, 
	for $1\le k\le N$,  there exists $C>0$ such that, for sufficiently small $\tau>0$ and $t\in[0,\tau]$, 
	\begin{align}
		\label{mesoFinalErrorEst}
		\mathbb E_\g\norm{\bar u_{N,\g}^{(k)}(t)-[v(t)]^{\otimes k}}_{L^1(\Gamma^k)}\le C (\tau + N^{-1/2}).
	\end{align}
\end{theorem}

 	\section{Numerical experiments}\label{sec5}
		
		In this section, we study two numerical experiments in order to validate the mean-field Yau--Yau
		filter (MFYYF): the Kuramoto
		model of coupled phase oscillators and a three-dimensional model of flocks of
		unmanned vehicles. 
		
		Throughout this paper, the terminal time is set to be $T=20$ and the signal--observation SDEs are integrated with the
		Euler--Maruyama method with time step $\Delta t=0.01$, which yields $L=2000$ filtering steps. The
		MFYYF solves the $d$-dimensional mean-field equation \eqref{MFE} on a uniform spatial grid.
		
		The performance of MFYYF is evaluated by the mean square error
		\begin{equation}\label{MSEdef}
			\mathrm{MSE}=\frac{1}{L+1}\sum_{\ell=0}^{L}\abs{m_{\tilde{h}}(t_\ell)-\hat{m}_{\tilde{h}}(t_\ell)}^2,
			\qquad t_\ell=\ell\,\Delta t,
		\end{equation}
		where 
		\begin{equation}
			m_{\tilde{h}}(t_{\ell}) = \frac{1}{N}\sum_{i=1}^{N}\tilde{h}(x_{i}(t_{\ell})),\ \ell = 0,1,\cdots,L,
		\end{equation}
		are the empirical mean of the quantities of interest $\tilde{h}$ and $\hat{m}_{\tilde{h}}(t_{\ell})$ are the estimation given by MFYYF. 
		
		Each reported value in this section is the average of \eqref{MSEdef} over $M$
		repetitions of the experiment ($M=50$ for the Kuramoto model and $M=20$ for the flocks
		model). 
		

		\subsection{Kuramoto model}\label{sec5C}
		The Kuramoto model is the standard paradigm for synchronization phenomena. It describes a
		population of $N$ phase oscillators, each of which adjusts its phase to the sine of the
		phase differences with the others, and it was introduced as a tractable reduction of the
		Winfree model of coupled biological oscillators; the derivation, the main variants and the
		many applications of the model in physics, chemistry, biology and engineering are reviewed
		in \cite{ABPV+}. Its mean-field version has a well-developed mathematical
		theory: as $N\to\infty$ the empirical measure converges to the solution of a McKean--Vlasov
		(nonlinear Fokker--Planck) equation whose stationary states undergo a phase transition
		between incoherence and synchronization, and the long-time and finite-size behaviour of the
		empirical measure around this limit have been analysed in \cite{BGP,BGPa}. In this
		subsection the noisy mean-field Kuramoto model is used as the test problem for the NLF
		problem.
		
		Let $d=n=1$ and $\Ga=\Rb$. The state process
		$X(t) = (X_{1}(t),\cdots,X_{N}(t))^{\top}$ satisfies the stochastic differential equation
		\begin{equation}
			\begin{aligned} 
			dX_i(t)&=\frac{1}{N}\sum_{j=1}^{N}\sin(X_i(t)-X_j(t))\,dt+dV_i(t),\\
			& i=1,\cdots,N.
			\end{aligned} 
			\label{KM1}
		\end{equation}
		Equation \eqref{KM1} is a Kuramoto-type model of $N$ coupled phase oscillators, in
		which each $X_i(t)$ is viewed as an angle and the interaction depends on the sine of the
		phase differences. The quantity of interest is the average phase behavior at each time
		$t$, described by the empirical mean of the sine function of $X_{i}(t)$:
		\begin{equation}
			m(t) = \frac{1}{N}\sum_{i=1}^{N}\sin (X_{i}(t)),\ 0\leq t\leq T.
		\end{equation}
		
		When the number $N$ of oscillators is large, it is impossible to track each $X_{i}(t)$ at
		each time. Alternatively, only the macro quantity $m(t)$ can be obtained with noisy
		observations, or only a small proportion of the phases can be observed, which leads to the
		two kinds of observation processes in the nonlinear filtering problems: i.e., the macro
		case
		\begin{equation}
			\begin{aligned} 
			dY(t) &= \kappa m(t) dt + dW(t) \\
			&= \frac{\kappa}{N}\sum_{i=1}^{N}\sin (X_{i}(t)) dt + dW(t),
			\end{aligned} 
		\end{equation}
		with $W(t)$ a standard one-dimensional Brownian motion, and the meso case
		\begin{equation}
			\begin{aligned} 
			dY(t) = &\kappa[\gamma_{1}(t)\sin (X_{1}(t)),\cdots,\gamma_{N}(t)\sin (X_{N}(t))]^{\top} dt \\
			&+ dW(t),
			\end{aligned} 
		\end{equation}
		with $W(t)$ a standard $N$-dimensional Brownian motion. In both cases the observation gain
		$\kappa>0$ fixes the relative weight of the observation noise; the experiments below use
		$\kappa=10$. The indicator process
		$\gamma(t) = (\gamma_{1}(t),\cdots,\gamma_{N}(t))^{\top}$ is uniformly distributed and
		satisfies
		\begin{equation}
			\sum_{i=1}^{N}\gamma_{i}(t) = [\alpha N],\ \forall \ 0\leq t\leq T,
		\end{equation}
		and $0 < \alpha < 1$ is the proportion of oscillators which can be observed at each time. The initial condition of the Kuramoto model is chosen as
		$v^{0}(x)=\mathcal{N}(x;\mu,1)$ with $\mu=0.25$ and
		$\si_0(\x)=\prod_{i=1}^{N}v^{0}(x_i)$
		
\begin{figure}[htbp]
			\centering
			\begin{subfigure}[b]{0.24\textwidth}
				\includegraphics[width=\textwidth]{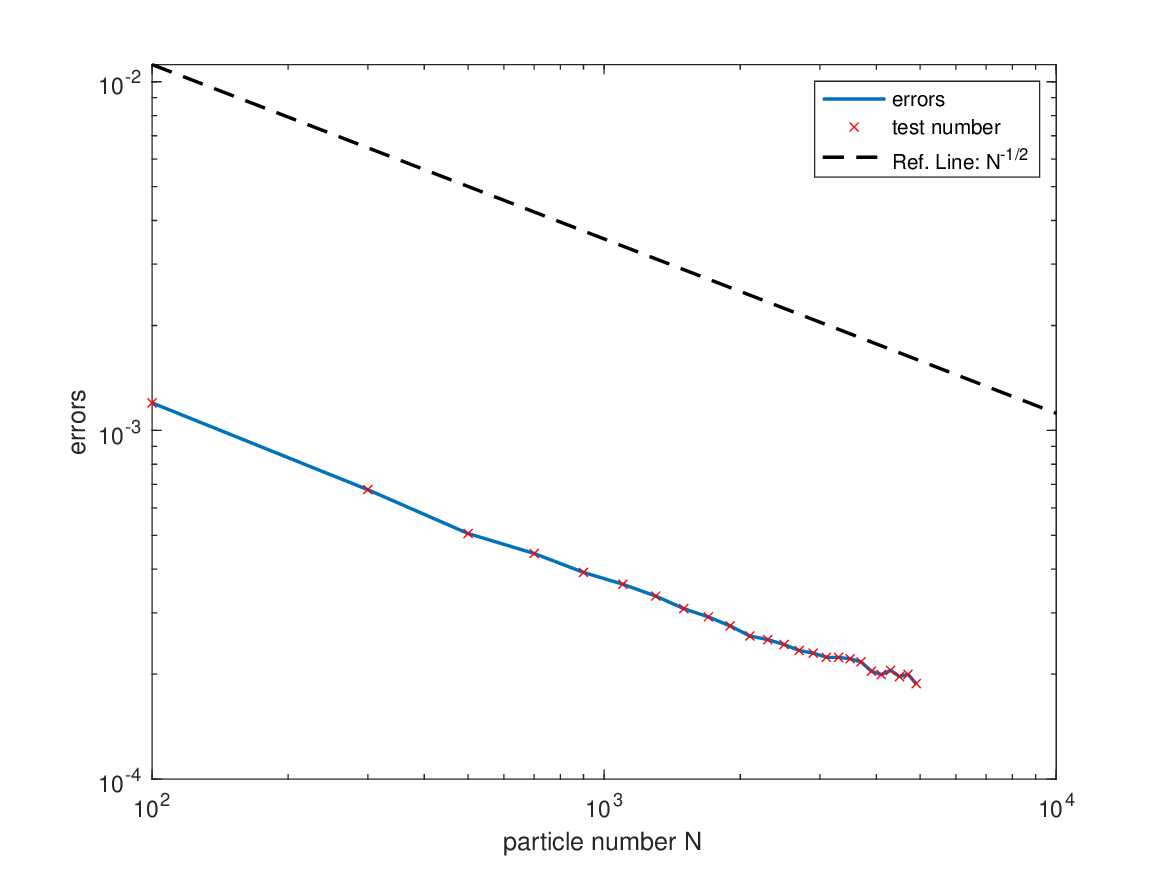}
				\caption{Mean square error vs. number of particles.}
			\end{subfigure}
			\hfill
			\begin{subfigure}[b]{0.24\textwidth}
				\includegraphics[width=\textwidth]{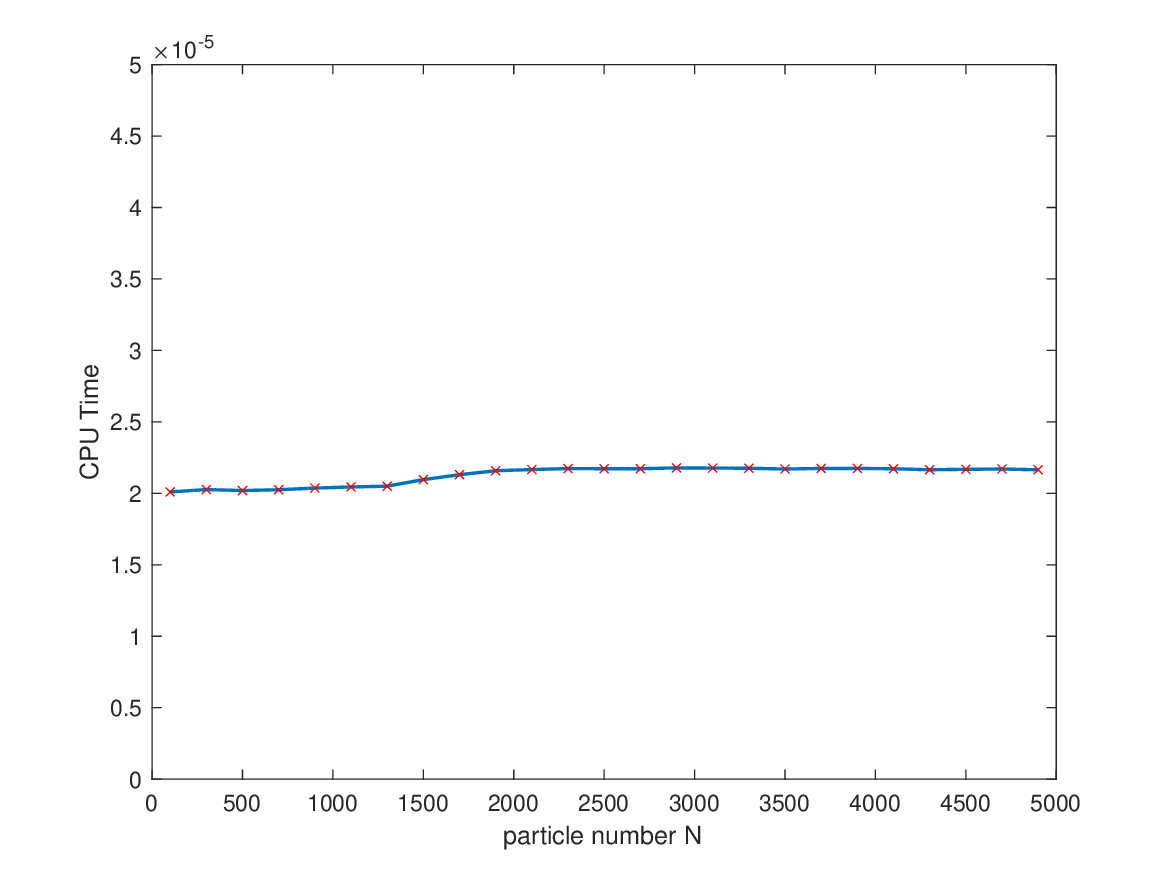}
				\caption{CPU time per step vs. number of particles.}
			\end{subfigure} 
			\caption{Macro-observation: Mean square error and CPU time vs. number of particles.}
			\label{fig:ma}
		\end{figure}

			For the macro case, {the mean-field equation \eqref{MFE} is numerically computed offline and the online update is implemented with \eqref{vIni}}. The mean square error and the average update CPU time of the estimation given by MFYYF are summarized in \figref{fig:ma}, with respect to the number of particles. In Panel (a), the coordinates in \figref{fig:ma} are in log scale and a straight line with slope $-\frac{1}{2}$ is also plotted for reference. The convergence rate of the mean square error with respect to the number of particles coincides with the theoretical result in Section \ref{sec4}. While the mean square error decreases as the number $N$ of particles increase, the average CPU time per update step remains the same. The CPU time cost for each update step is only around $2\times 10^{-5}$ seconds, which illustrates the capability of MFYYF to deal with arbitrarily high dimensional problems. 

\begin{figure}[htbp]
			\centering
			\begin{subfigure}[b]{0.24\textwidth}
				\includegraphics[width=\textwidth]{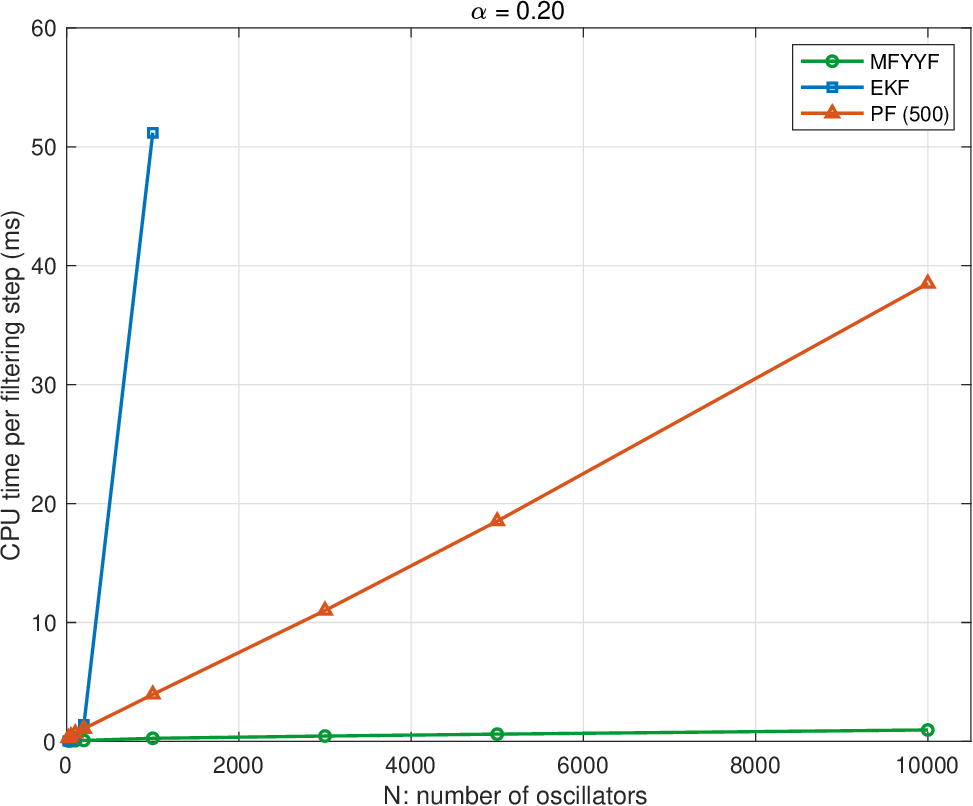}
				\caption{CPU time per filtering step versus $N$ at $\al=0.20$, linear axes
					(EKF up to $N=1000$).}
				\label{fig:km_timeN}
			\end{subfigure}
			\hfill
				\begin{subfigure}[b]{0.24\textwidth}
				\includegraphics[width=\textwidth]{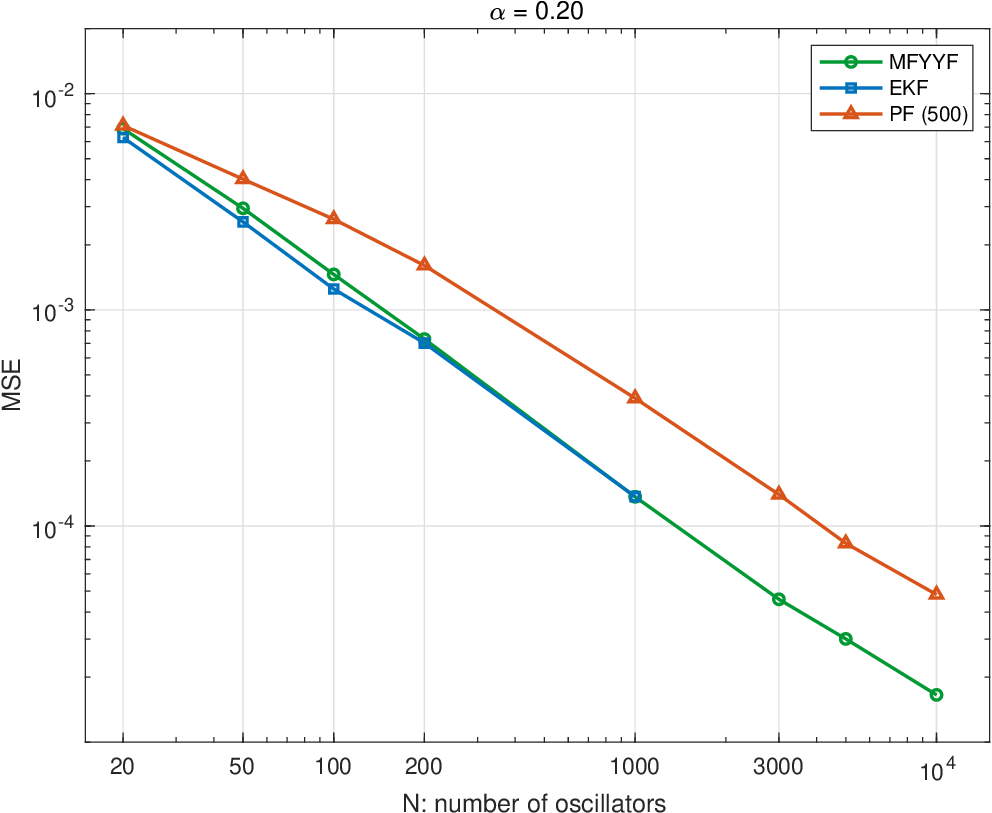}
				\caption{MSE versus $N$ at $\al=0.20$, log-log axes (EKF up to $N=1000$).}
				\label{fig:km_errN}
			\end{subfigure} \\
			\begin{subfigure}[b]{0.24\textwidth}
			\includegraphics[width=\textwidth]{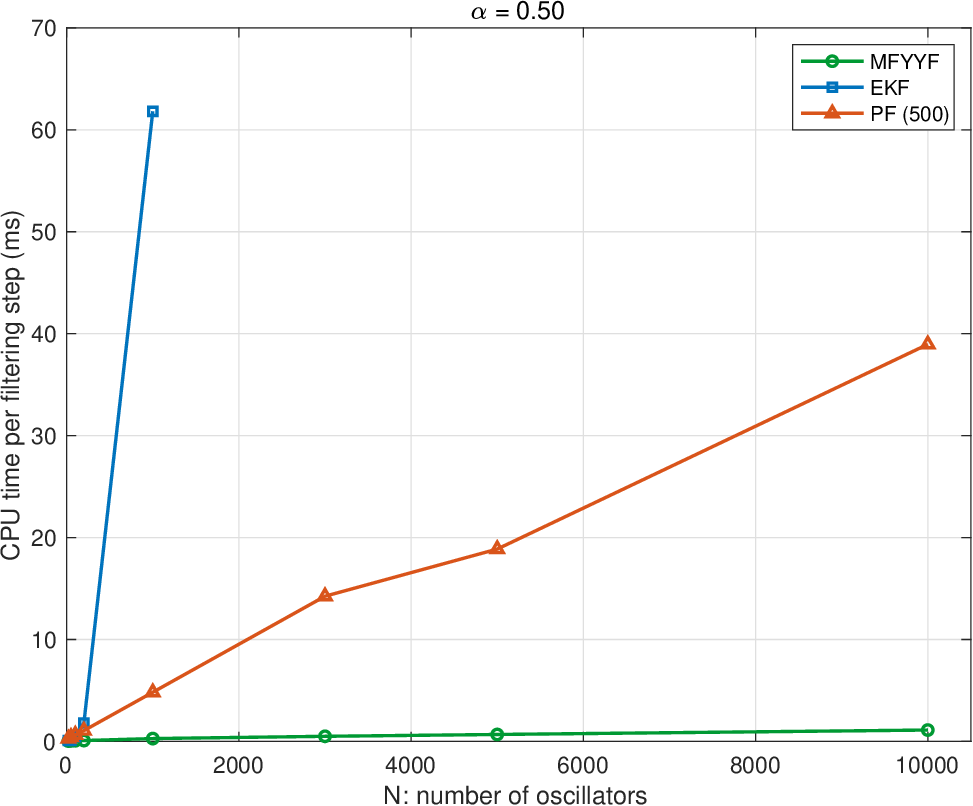}
			\caption{CPU time per filtering step versus $N$ at $\al=0.50$, linear axes
				(EKF up to $N=1000$).}
			\label{fig:km05_timeN}
		\end{subfigure}
		\hfill
		\begin{subfigure}[b]{0.24\textwidth}
			\includegraphics[width=\textwidth]{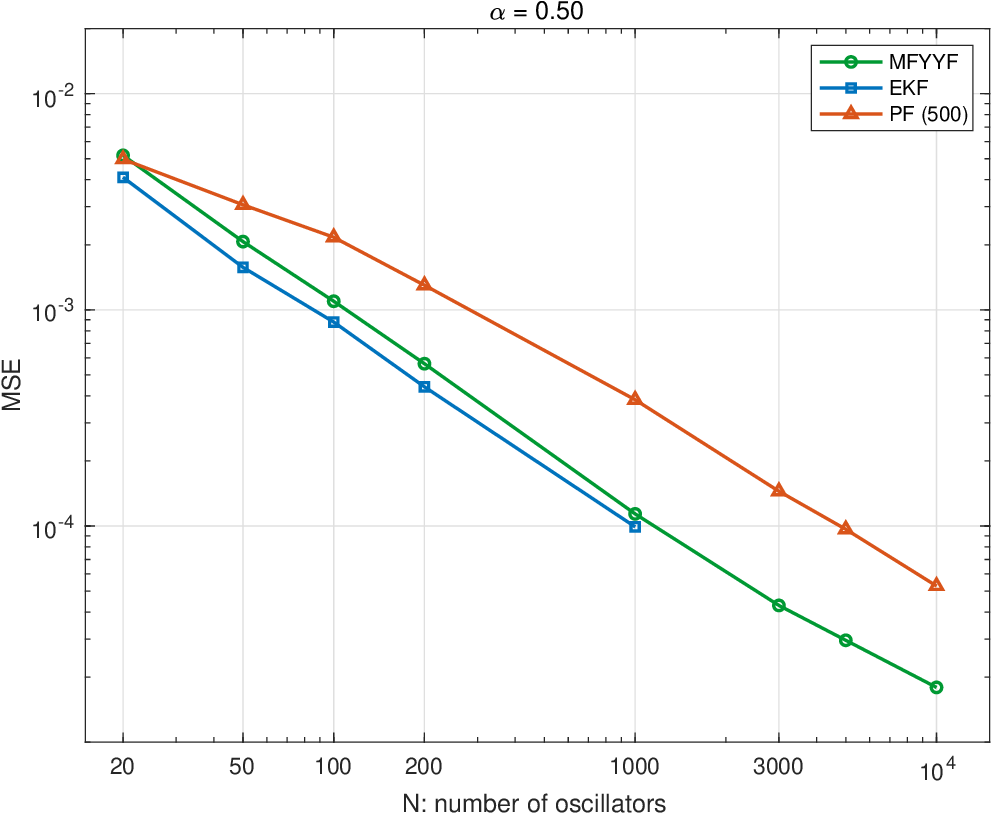}
			\caption{MSE versus $N$ at $\al=0.50$, log-log axes (EKF up to $N=1000$).}
			\label{fig:km05_errN}
		\end{subfigure}
			\caption{Comparison of MFYYF, EKF and PF for the Kuramoto-type model \eqref{KM1}
				with meso observations. (a) CPU time per
				filtering step versus $N$ at $\al=0.20$ on a linear scale; (b) MSE \eqref{MSEdef}
				versus $N$ at $\al=0.20$ on a log-log scale; (c) CPU time per filtering step versus $N$
								on a linear scale; (d) MSE \eqref{MSEdef} versus $N$ on a log-log scale. Green
								circles: MFYYF; blue squares: EKF; red triangles: PF with $500$ particles. The EKF curve stops at $N=1000$.}
			\label{fig:km_err}
		\end{figure}

\begin{figure}[htbp]
			\centering
			\begin{subfigure}[b]{0.24\textwidth}
				\includegraphics[width=\textwidth]{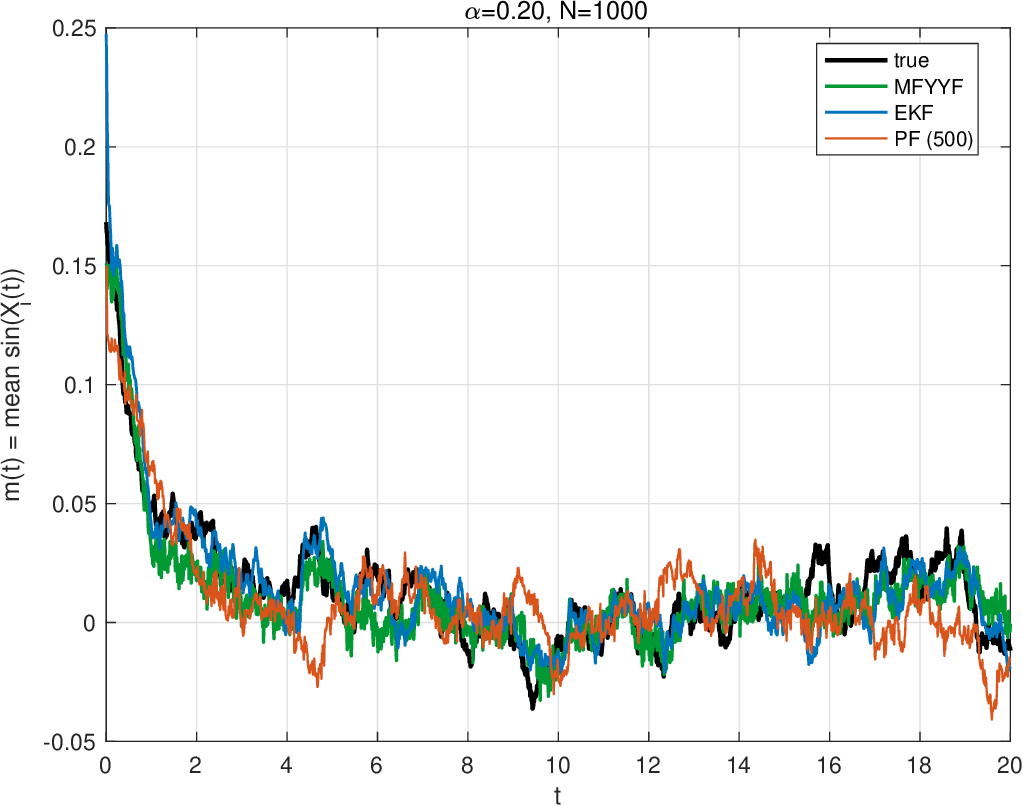}
				\caption{$\al=0.20$, $N=1000$.}
				\label{fig:2.3}
			\end{subfigure}
			\hfill
			\begin{subfigure}[b]{0.24\textwidth}
				\includegraphics[width=\textwidth]{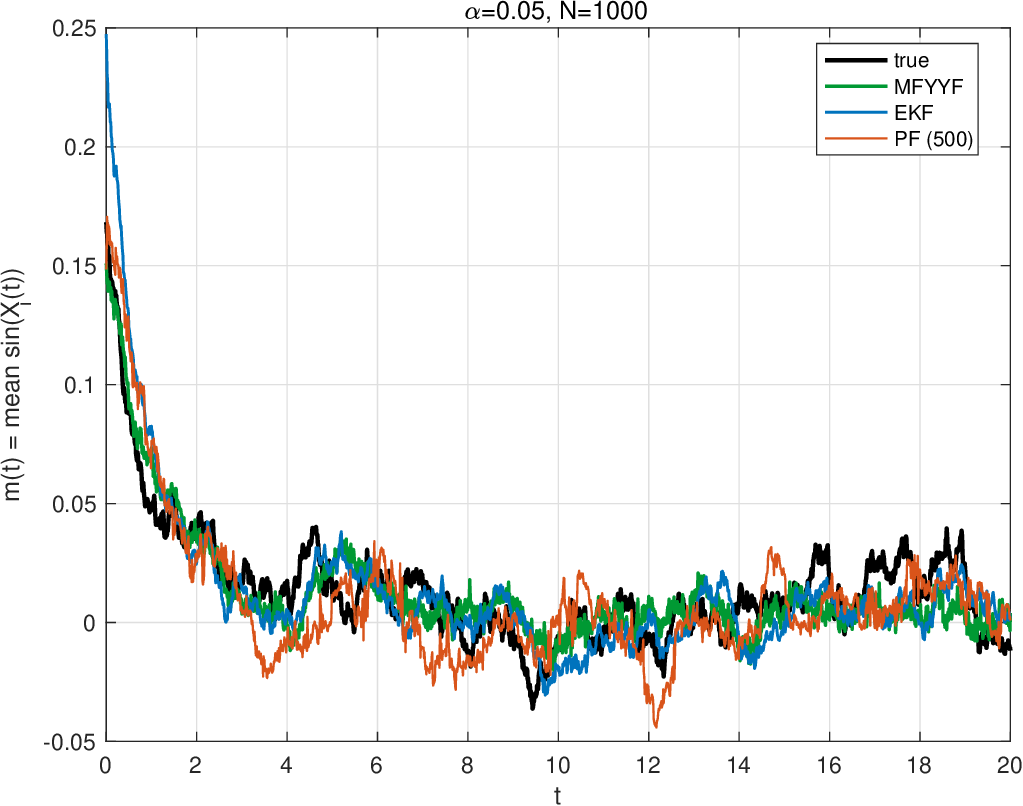}
				\caption{$\al=0.05$, $N=1000$.}
				\label{fig:2.4}
			\end{subfigure} \\
			\begin{subfigure}[b]{0.24\textwidth}
				\includegraphics[width=\textwidth]{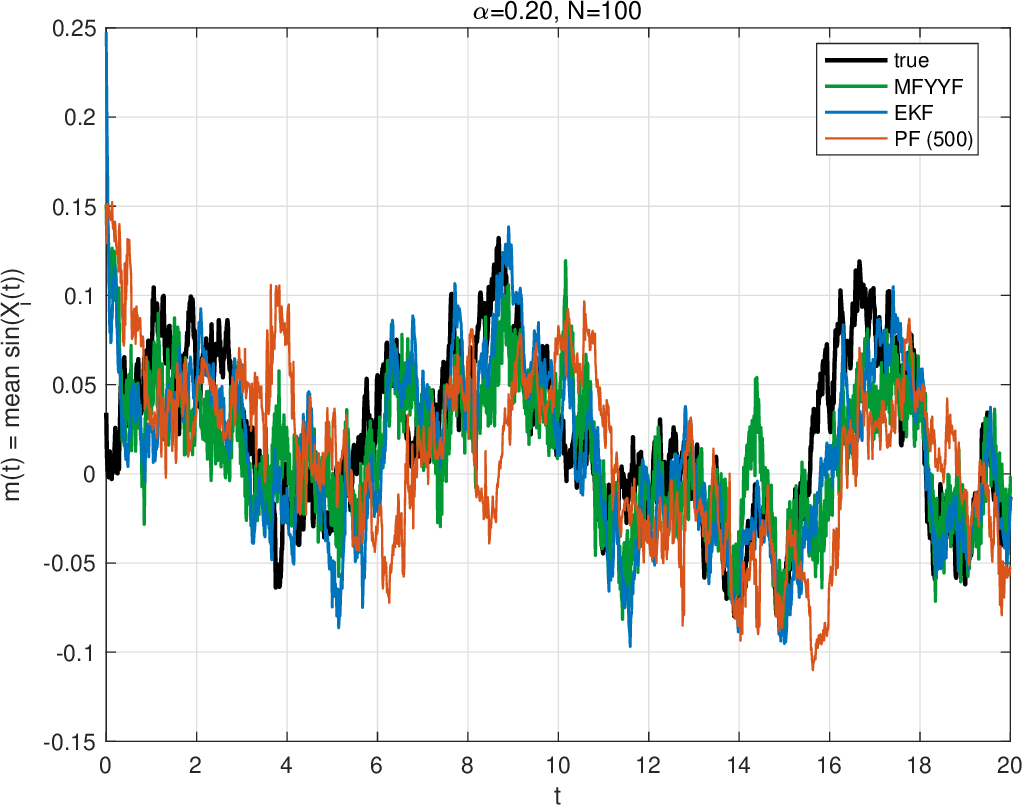}
				\caption{$\al=0.20$, $N=100$.}
				\label{fig:2.1}
			\end{subfigure}
			\hfill
			\begin{subfigure}[b]{0.24\textwidth}
				\includegraphics[width=\textwidth]{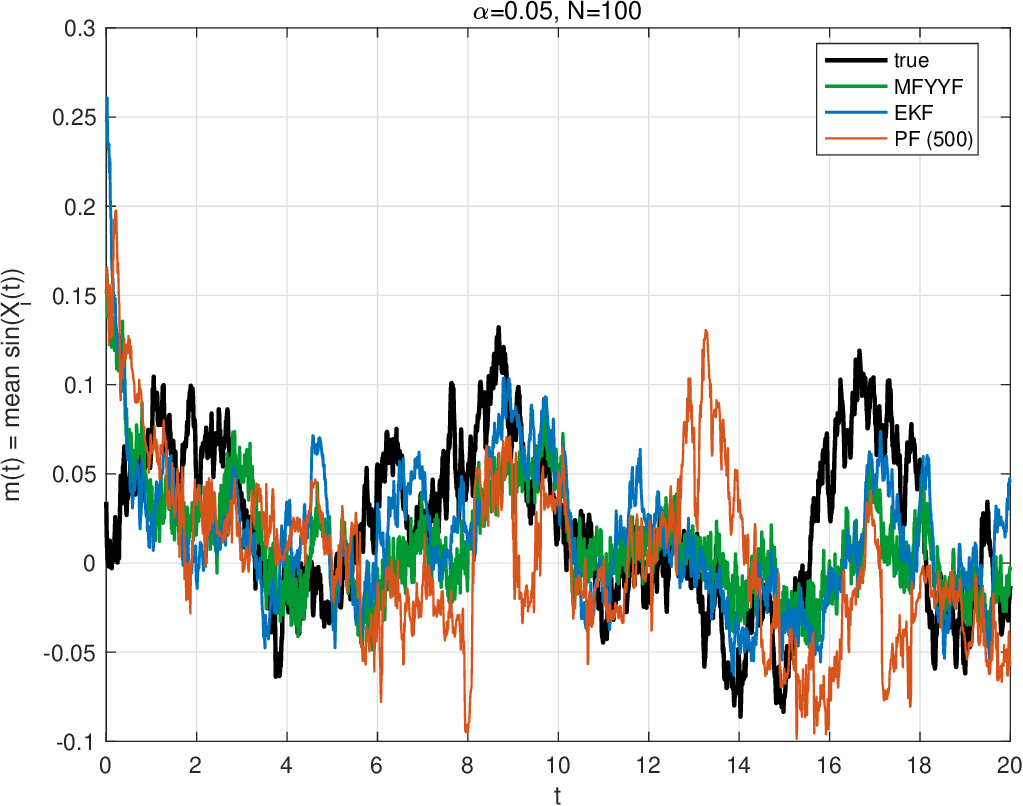}
				\caption{$\al=0.05$, $N=100$.}
				\label{fig:2.2}
			\end{subfigure}
			\caption{Filtered average phase behavior $m(t)$ for the Kuramoto-type model
				\eqref{KM1} with meso observations. Black: true empirical
				mean; green: MFYYF; blue: EKF; red: PF with $500$ particles.
				(a) $\al=0.20$, $N=1000$; (b) $\al=0.05$, $N=1000$; (c) $\al=0.20$, $N=100$;
				(d) $\al=0.05$, $N=100$. Panels (a)--(b) use the same true signal, and so do
				panels (c)--(d); only the observation proportion changes.}
			\label{fig:km_traj}
		\end{figure}

		For the meso case, {the mean-field equation \eqref{MFE1} is numerically computed offline and the online update is implemented with \eqref{vIni1}}. The extended Kalman filters (EKF) for the $N$-dimensional state, as well as bootstrap particle filters (PF) with $M_{\mathrm{pf}}=500$ particles, are implemented for comparison. Results on the mean square error and computation time are collected in
		\tabref{tab:kmN}--\tabref{tab:kmN05} and are illustrated in \figref{fig:km_err} and \figref{fig:km_traj}. 
		
	\figref{fig:km_err} collects the dependence of the computational cost and of the accuracy
	on the number of oscillators and on the observed proportion. Panels~(a) and~(c) show that the CPU
	time per filtering step grows approximately linearly with $N$ for our proposed MFYYF and for the PF with a fixed number of particles, whereas the computational cost of the EKF grows quite rapidly, with a complexity of $O(N^3)$. Moreover, the CPU time of MFYYF is negligible compared with that of the PF with 500 particles, especially when the number $N$ of oscillators is large. Panels~(b) and~(d) show that, for a fixed observation proportion $\alpha = 0.2$ or $\alpha = 0.5$, the mean square errors of all three methods decrease, and our proposed MFYYF performs as well as the EKF while being about 200 times faster than the EKF at $N=1000$. This computational advantage becomes increasingly pronounced as $N$ increases, which indicates that even when the dimension $N$, understood in the conventional sense, is so large that the EKF can no longer meet the real-time requirement, MFYYF can still maintain a real-time update manner.
		
		Representative trajectories of the estimated average phase behavior is shown in \figref{fig:km_traj} with different observation proportion $\alpha$ and oscillator number $N$. The trajectories in \figref{fig:km_traj} demonstrate that MFYYF can achieve satisfactory performance in trajectory tracking.
		
		\begin{table}[htbp]
			\centering
			\small
			\renewcommand{\arraystretch}{1.2}
			\caption{Kuramoto-type model \eqref{KM1} with meso observations and $\al=0.20$:
				MSE \eqref{MSEdef} and CPU time per filtering step versus $N$, for MFYYF, EKF and
				PF ($500$ particles). Each entry is the mean over $M=10$ independent seeds. The
				EKF was run up to $N=1000$; for $N=3000,5000,10000$ its entries are marked by
				``-''. The CPU time refers to the filter loop only and was measured serially;
				for the MFYYF and the PF at $N\ge1000$ it comes from a separate serial run of
				three repetitions.}
			\label{tab:kmN}
			\resizebox{\linewidth}{!}{
			\begin{tabular}{ccccccc}
				\hline
				\multirow{2}{*}{$N$} & \multicolumn{3}{c}{MSE ($\times10^{-3}$)} & \multicolumn{3}{c}{CPU/step (ms)} \\
				\cline{2-7}
				& MFYYF & EKF & PF & MFYYF & EKF & PF \\
				\hline
				20 & 6.89 & \textbf{6.27} & 7.13 & \textbf{0.036 }& 0.037 & 0.287 \\
				50 & 2.95 & \textbf{2.55} & 4.02 & \textbf{0.054} & 0.115 & 0.429 \\
				100 & 1.46 & \textbf{1.25} & 2.63 & \textbf{0.066} & 0.401 & 0.681 \\
				200 & 0.733 & \textbf{0.702} & 1.60 & \textbf{0.083 }& 1.394 & 1.068 \\
				1000 & \textbf{0.137} & \textbf{0.137} & 0.390 & \textbf{0.263 }& 51.175 & 3.948 \\
				3000 & \textbf{0.0458} & -- & 0.140 & \textbf{0.451} & -- & 11.009 \\
				5000 & \textbf{0.0300} & -- & 0.0832 &\textbf{ 0.611} & -- & 18.520 \\
				10000 & \textbf{0.0165} & -- & 0.0482 & \textbf{0.963} & -- & 38.507 \\
				\hline
			\end{tabular}
		}
		\end{table}
		
		\begin{table}[htbp]
			\centering
			\small
			\renewcommand{\arraystretch}{1.2}
			\caption{Kuramoto-type model \eqref{KM1} with meso observations and $N=100$:
				MSE \eqref{MSEdef} and CPU time per filtering step versus the observed proportion
				$\al$, for MFYYF, EKF and PF ($500$ particles). Each entry is the mean over
				$M=10$ independent seeds; the CPU time refers to the filter loop only and was
				measured serially.}
			\label{tab:kmalpha}
			\resizebox{\linewidth}{!}{
			\begin{tabular}{ccccccc}
				\hline
				\multirow{2}{*}{$\al$} & \multicolumn{3}{c}{MSE ($\times10^{-3}$)} & \multicolumn{3}{c}{CPU/step (ms)} \\
				\cline{2-7}
				& MFYYF & EKF & PF & MFYYF & EKF & PF \\
				\hline
				0.05 & \textbf{2.44} & 2.61 & 3.47 & \textbf{0.062} & 0.360 & 0.674 \\
				0.10 & 1.68 & \textbf{1.65} & 3.06 & \textbf{0.063 }& 0.374 & 0.676 \\
				0.20 & 1.50 & \textbf{1.36 }& 2.68 &\textbf{ 0.065} & 0.392 & 0.678 \\
				0.30 & 1.29 & \textbf{1.04} & 2.21 & \textbf{0.066 }& 0.430 & 0.686 \\
				0.50 & 1.07 & \textbf{0.904} & 2.11 &\textbf{ 0.067 }& 0.491 & 0.694 \\
				\hline
			\end{tabular}
		}
		\end{table}

		\begin{table}[htbp]
			\centering
			\small
			\renewcommand{\arraystretch}{1.2}
			\caption{Kuramoto-type model \eqref{KM1} with meso observations and $\al=0.50$:
				MSE \eqref{MSEdef} and CPU time per filtering step versus $N$, for MFYYF, EKF and
				PF ($500$ particles). Each entry is the mean over $M=10$ independent seeds. The
				EKF was run up to $N=1000$; for $N=3000,5000,10000$ its entries are marked by
				``-''. The CPU time refers to the filter loop only and was measured serially.}
			\label{tab:kmN05}
			\resizebox{\linewidth}{!}{
			\begin{tabular}{ccccccc}
				\hline
				\multirow{2}{*}{$N$} & \multicolumn{3}{c}{MSE ($\times10^{-3}$)} & \multicolumn{3}{c}{CPU/step (ms)} \\
				\cline{2-7}
				& MFYYF & EKF & PF & MFYYF & EKF & PF \\
				\hline
				20 & 5.18 &\textbf{ 4.10} & 4.98 & \textbf{0.033} & 0.089 & 0.270 \\
				50 & 2.07 & \textbf{1.57} & 3.06 & \textbf{0.056} & 0.136 & 0.429 \\
				100 & 1.10 & \textbf{0.878} & 2.17 & \textbf{0.067} & 0.471 & 0.656 \\
				200 & 0.563 & \textbf{0.440} & 1.30 & \textbf{0.085} & 1.805 & 1.060 \\
				1000 & 0.114 & \textbf{0.0991} & 0.384 &\textbf{ 0.279 }& 61.808 & 4.822 \\
				3000 & \textbf{0.0429 }& -- & 0.145 & \textbf{0.501 }& -- & 14.242 \\
				5000 & \textbf{0.0296 }& -- & 0.0966 & \textbf{0.681} & -- & 18.869 \\
				10000 & \textbf{0.0179} & -- & 0.0528 & \textbf{1.114} & -- & 38.956 \\
				\hline
			\end{tabular}
		}
		\end{table}

	\subsection{Flocks of unmanned vehicles}\label{sec41}
		
		Let $d=3$, $n=3$, and $\Ga=\Rb^{3}$. Consider the NLF problem
		\begin{equation}
			\label{UVE}
			\begin{aligned} 
			dX_i=&\frac{0.1}{N}\sum_{j=1}^{N}\frac{X_i-X_j}{\abs{X_i-X_j}} \\
			&\times 
			\del{2e^{-0.4\abs{X_i-X_j}}-0.5e^{-0.2\abs{X_i-X_j}}}dt+dV_i.
			\end{aligned} 
		\end{equation}
		The setup in \eqref{UVE} corresponds to
		\eqref{fCond}--\eqref{hCond2} with
		\begin{equation}
			\begin{aligned} 
			&K(x_i,x_j)=0.1\,\frac{x_i-x_j}{\abs{x_i-x_j}} \\
			&\times
			\del{2e^{-0.4\abs{x_i-x_j}}-0.5e^{-0.2\abs{x_i-x_j}}}\ \ \text{for } x_i\neq x_j,\\
			&K(x,x)=0.
			\end{aligned} 
		\end{equation}
		The kinetic equation governing the motion of $X_i$ originates from the first-order
		potential flow $\dot x_i=-\frac1N\grad\sum_j U(\abs{x_i-x_j})$ with pairwise interaction,
		where $U(\rho)=C_re^{-\rho/\l_r}-C_ae^{-\rho/\l_a}$ is the Morse potential. The choice of
		parameters in \eqref{UVE} amounts to $C_r=0.5$, $\l_r=2.5$, $C_a=0.25$, $\l_a=5$,
		corresponding to short-range repulsion and long-range attraction. 
		
		Here we consider the observation process in the meso case with position-only observations
		of the selected particles,
		\begin{equation}
			dY(t)=\kappa[\gamma_{1}(t)X_{1}^{\top}(t),\cdots,\gamma_{N}(t)X_{N}^{\top}(t)]^{\top}dt+dW(t),
		\end{equation}
		where $Y,W\in\Rb^{3N}$, $\kappa=10$, and at each time the subset of $\lfloor\al N\rfloor$
		observed particles is drawn uniformly at random. {In this case, the mean-field equation \eqref{MFE1} is numerically computed offline and the initial condition update is given by \eqref{vIni1}. }
		
		The true states are generated by the Euler--Maruyama scheme for \eqref{UVE} with
		$dt=0.01$, starting from i.i.d.\ $X_i(0)\sim\mathcal N(0,I_3)$, and the filter is initialized
		with $v^{0}(x)=(2\pi)^{-3/2}e^{-\abs{x}^{2}/2}$ and $\si_0(\x)=\prod_{i=1}^{N}v^{0}(x_i)$.
		The mean-field equation \eqref{MFE} is discretized on the cube $[-1.5,1.5]^{3}$ with mesh
		size $h=0.1$ ($31^{3}=29\,791$ nodes). The non-local drift is evaluated by a zero-padded FFT
		convolution with the Morse kernel truncated at $R_c=7$, advection is treated by first-order
		upwind differences, diffusion by a seven-point stencil. The time step is
		$\Delta t=0.01$. Each configuration is repeated $M=20$ times.
		
		\begin{figure}[htbp]
			\centering
			\begin{subfigure}[b]{0.49\textwidth}
				\includegraphics[width=\textwidth]{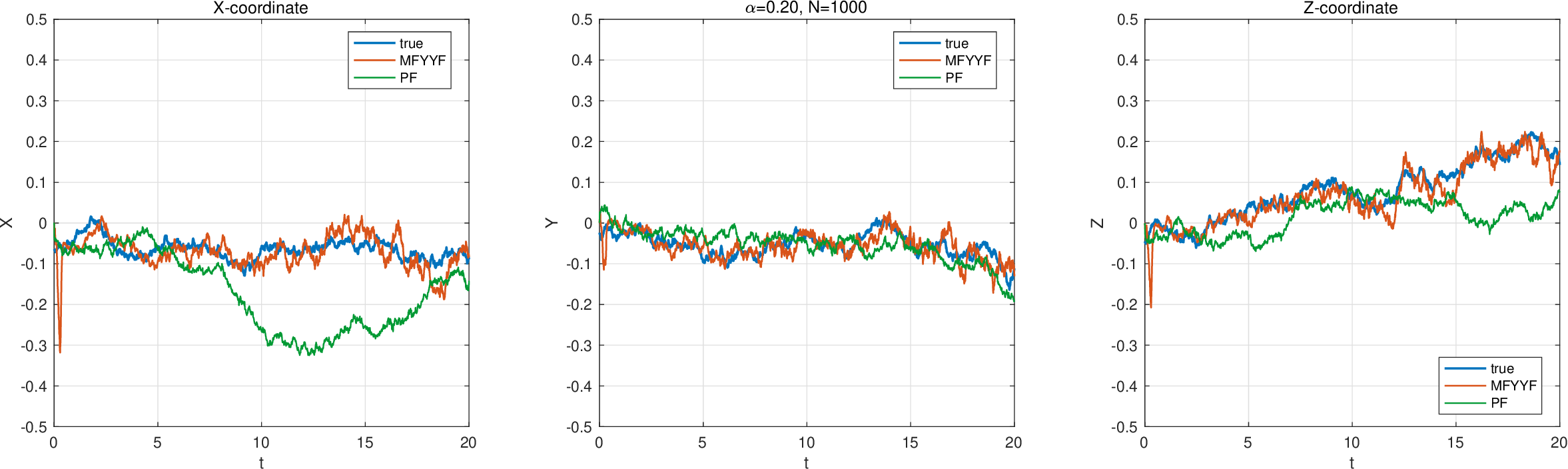}
				\caption{$\alpha=0.2$, $N = 1000$.}
				\label{fig:3.1}
			\end{subfigure} \\
			\begin{subfigure}[b]{0.49\textwidth}
				\includegraphics[width=\textwidth]{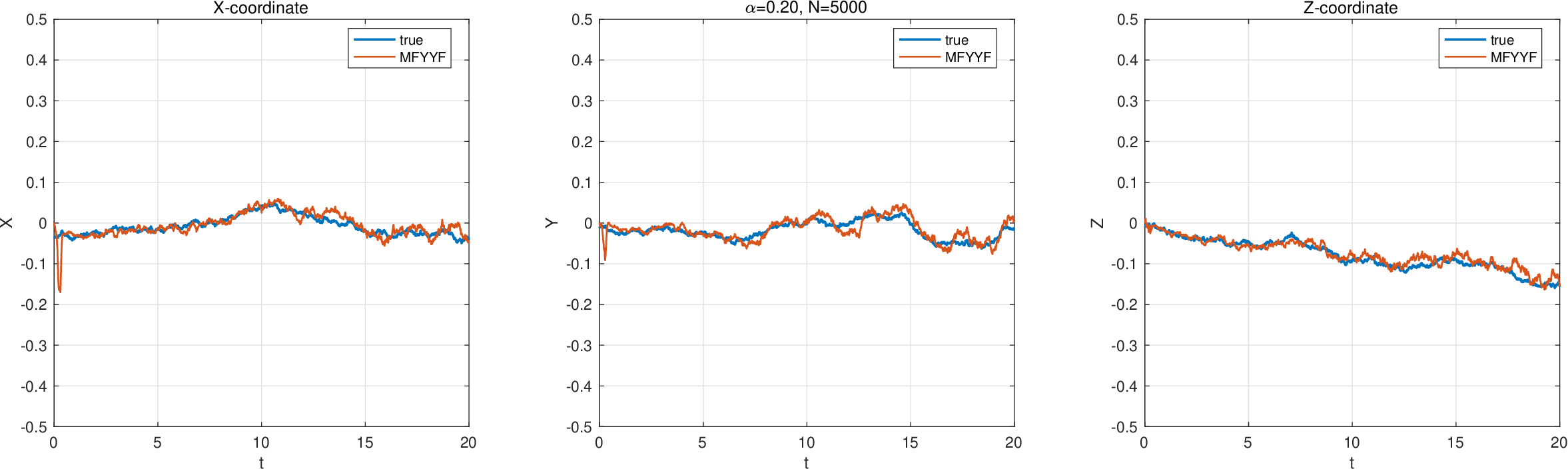}
				\caption{$\alpha=0.2$, $N = 5000$.}
				\label{fig:3.2}
			\end{subfigure} \\
			\begin{subfigure}[b]{0.49\textwidth}
				\includegraphics[width=\textwidth]{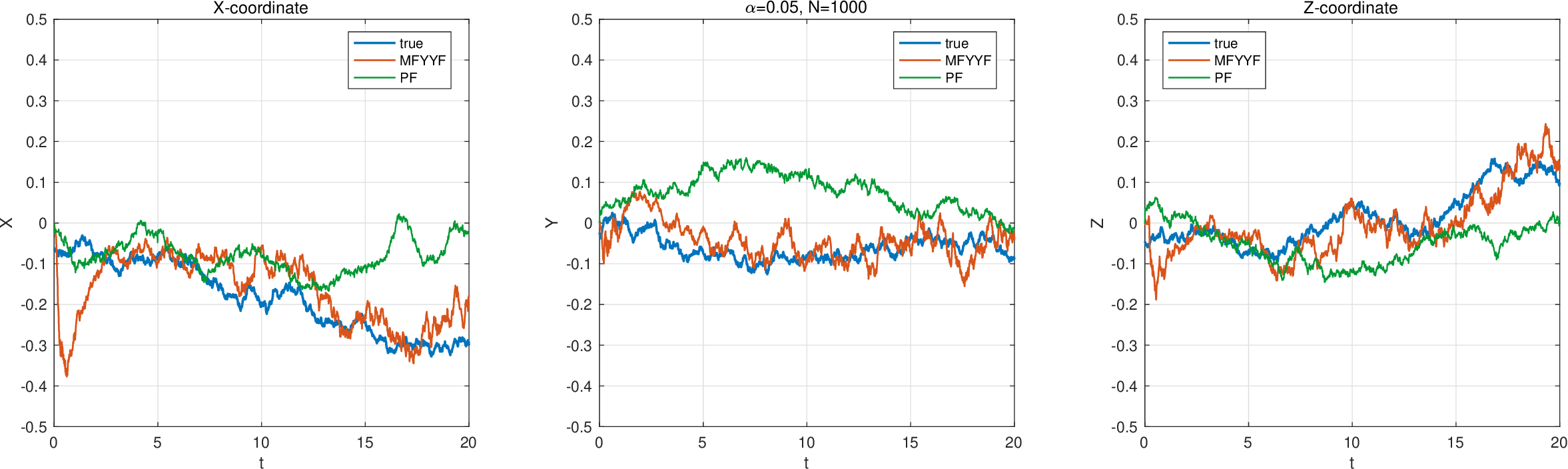}
				\caption{$\alpha=0.05$, $N = 1000$.}
				\label{fig:3.3}
			\end{subfigure}
			\caption{Coordinates of the filtered mean position for the flocks model \eqref{UVE}
				with $\kappa=10$. In each panel, blue is the true empirical mean and orange the MFYYF
				estimate obtained by observing a random subset of fraction $\al$ of the particles
				and green the bootstrap particle filter applied to the same true
				trajectory and the same observations ($100$ particles); for $N=5000$ the PF is
				omitted; the three columns show the $x$-, $y$-, and $z$-coordinates over $[0,20]$.
				(a) $\al=0.2$, $N=1000$; (b) $\al=0.2$, $N=5000$; (c) $\al=0.05$, $N=1000$. All
				panels use the same vertical scale $[-0.5,0.5]$. A short transient during the first
				time unit is visible; afterwards the estimate follows the true mean, the agreement
				improving with $N$ and $\al$. }
			\label{fig:flock_err}
		\end{figure}
		
		\figref{fig:flock_err} shows the three coordinates of the mean position for three
		configurations. In panel~(a), with $\al=0.20$ and $N=1000$, the filter exhibits a transient
		during the first time unit, in which the estimate of the $x$-coordinate drops to about
		$-0.30$, and then recovers and follows the true mean within roughly $0.02$--$0.05$ for the
		rest of the horizon; the $y$- and $z$-coordinates are tracked more closely, with deviations
		of about $0.02$. The estimation trajectory is more close to the true one in panel~(b), with $\al=0.20$ and $N=5000$, while in panel~(c), with $\al=0.05$ and
		$N=1000$, the tracking accuracy is slightly lower than the result in panel (a) because fewer particles are observed.

The two $N=1000$ configurations are also used to compare the MFYYF with a bootstrap particle
filter driven by exactly the same observations. With $100$ particles the time-averaged
deviation of the PF from the true mean is $0.151$ at $\al=0.20$ and $0.218$ at $\al=0.05$,
that is, $3.4$ and $2.4$ times the corresponding MFYYF values, and the green curves in
\figref{fig:flock_err} depart visibly from the true trajectory after a few time units. For
$N=5000$ the PF is not affordable and is therefore omitted from panel~(b).
		
\begin{figure}[htbp]
			\centering
			\includegraphics[width=0.49\textwidth]{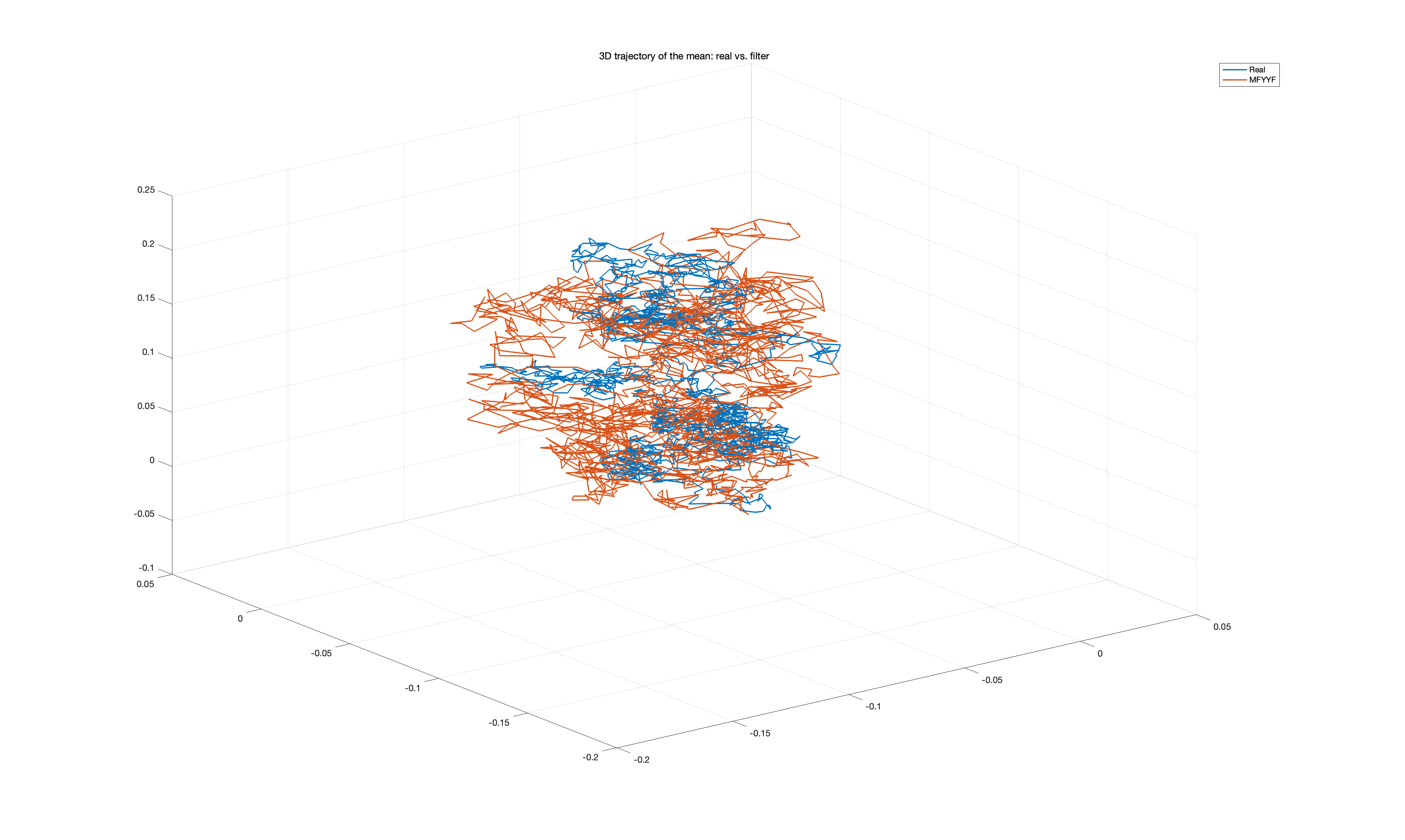}
			\caption{Three-dimensional trajectory of the empirical mean position for the flocks model
				\eqref{UVE} with $\al=0.2$ and $N=1000$. Blue: true mean; orange: MFYYF estimate.
				The curves are plotted for $t\in[1,20]$ to omit the initial transient. The filtered
				path is more irregular and slightly wider than the true one but remains centered on
				it.}
			\label{fig:4}
		\end{figure}

		The three-dimensional trajectory of the mean position is shown in \figref{fig:4} for
		$\al=0.2$ and $N=1000$. The filter follows nearly the same wandering path as the true mean, from the initial region near the origin to the upper part of the box $(z\approx 0.2)$ and back, with its center remaining close to the true trajectory.
		
		\begin{figure}[htbp]
			\centering
			\begin{subfigure}[b]{0.24\textwidth}
				\includegraphics[width=\textwidth]{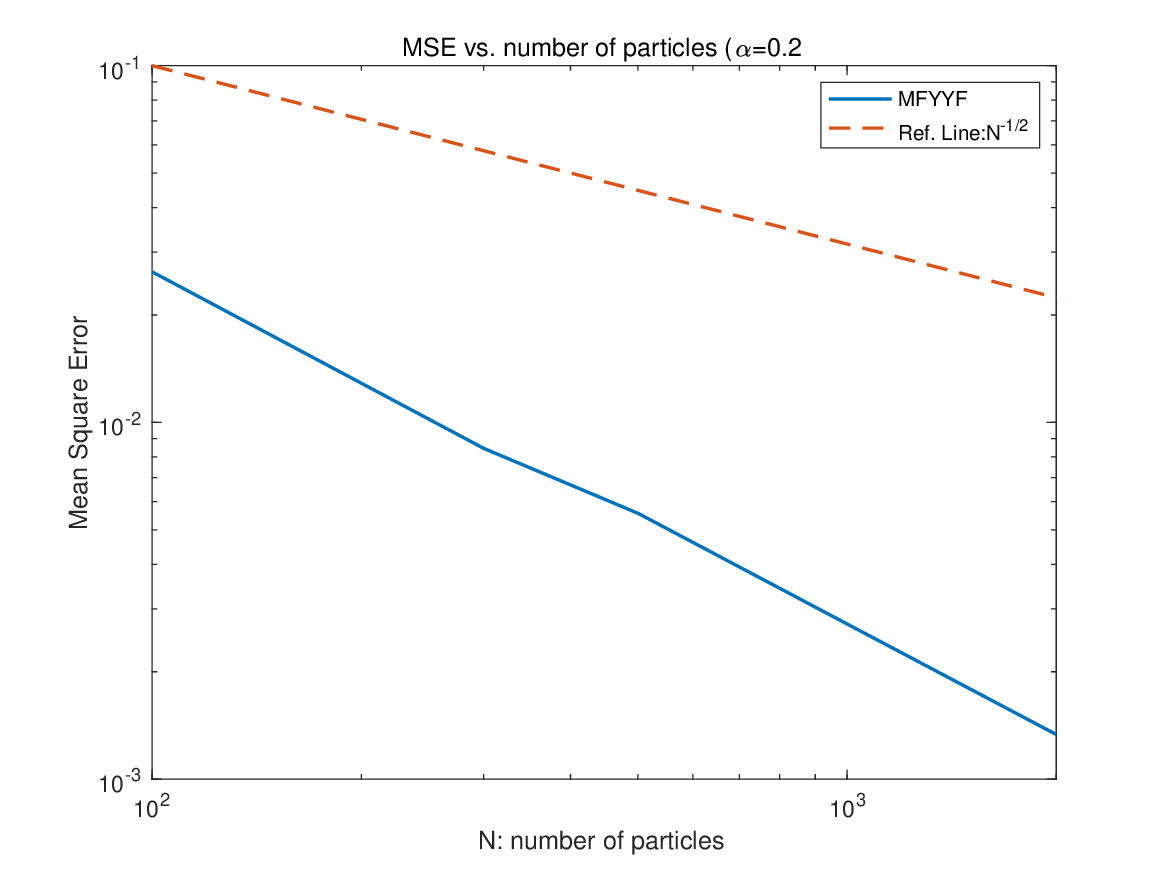}
				\caption{MSE versus $N$ at $\al=0.20$ on a log-log scale; the dashed line is the
					reference $N^{-1/2}$.}
				\label{fig:flock_mse_N}
			\end{subfigure}
			\hfill
			\begin{subfigure}[b]{0.24\textwidth}
				\includegraphics[width=\textwidth]{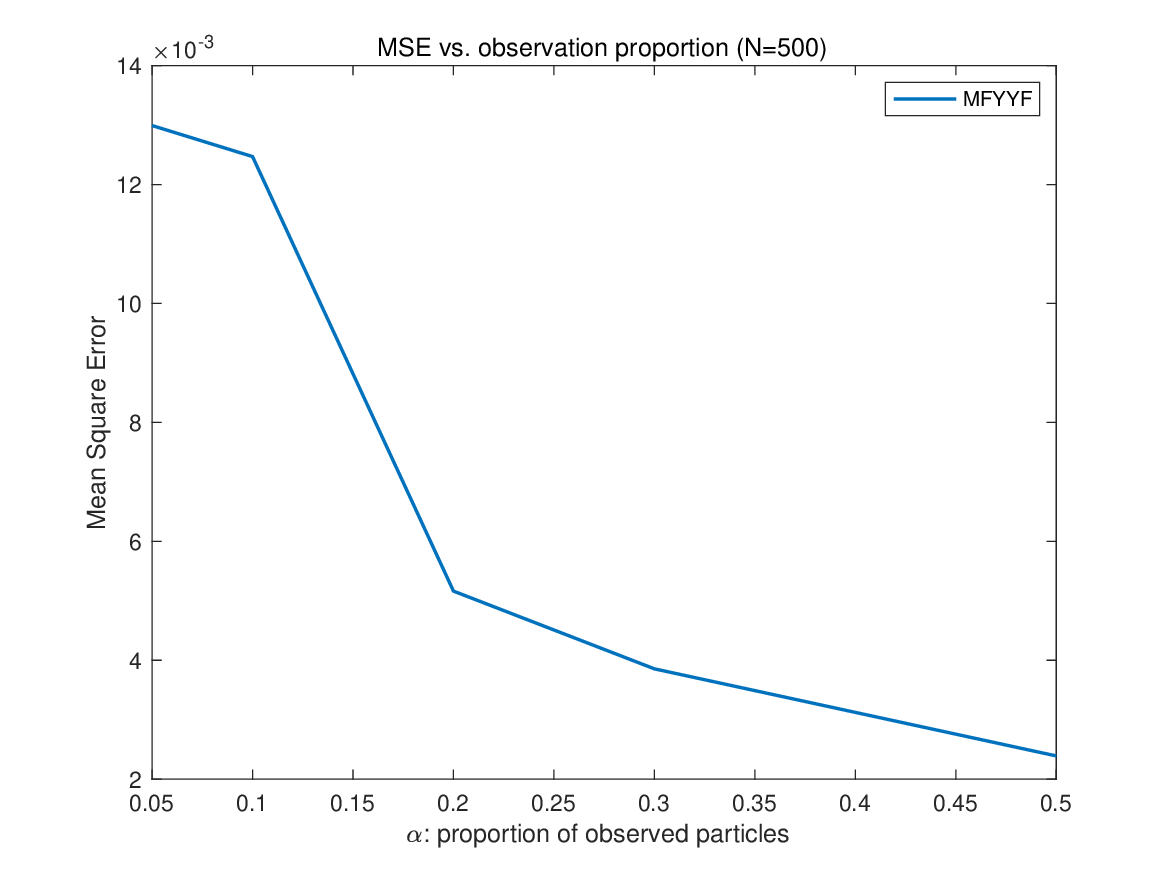}
				\caption{MSE versus $\al$ at $N=500$ on a linear scale.}
				\label{fig:flock_mse_alpha}
			\end{subfigure}
			\caption{MSE \eqref{MSEdef} of the MFYYF for the flocks model \eqref{UVE} with random
				observations of fraction $\al$ of the particles. (a) MSE versus $N$ at $\al=0.20$ on
				a log-log scale; the dashed line is the reference $N^{-1/2}$. (b) MSE versus $\al$
				at $N=500$ on a linear scale. Each value is the mean over $M=20$ runs; the
				corresponding standard deviations are reported in Tables III--IV.}
			\label{fig:flock_mse}
		\end{figure}
		
		\figref{fig:flock_mse} and \tabref{tab:flockN}--\tabref{tab:flockalpha} summarize the MSE
		of the flocks model. In panel~(a) of \figref{fig:flock_mse} the MSE decreases from $2.65\times10^{-2}$ at $N=100$ to
		$1.38\times10^{-3}$ at $N=2000$, with a dashed reference
		line $N^{-1/2}$. Panel~(b)
		shows that, for $N=500$, the MSE decreases from $1.40\times10^{-2}$ at $\al=0.05$ to
		$2.29\times10^{-3}$ at $\al=0.50$. 
		
		The CPU time per filtering step is essentially constant, ranging from $2.05$~ms to $2.08$~ms,
		for all values of $N$ and $\al$ considered, which demonstrates the capability of the proposed MFYYF to provide real-time estimation for large flocks of objectives interacting through mean-field interactions in three-dimensional space.
		
		\begin{table}[htbp]
			\centering
			\renewcommand{\arraystretch}{1.2}
			\caption{Flocks model with $\al=0.20$: MSE \eqref{MSEdef} and CPU time per filtering step
				versus $N$. }
			\label{tab:flockN}
			\begin{tabular}{ccc}
				\hline
				$N$ & MSE ($\times10^{-3}$) & CPU/step (ms) \\
				\hline
				100  & $26.5 \pm 3.7$   & 2.08 \\
				300  & $8.72 \pm 0.89$  & 2.08 \\
				500  & $5.48 \pm 0.73$  & 2.07 \\
				1000 & $2.61 \pm 0.35$  & 2.05 \\
				2000 & $1.38 \pm 0.15$  & 2.07 \\
				\hline
			\end{tabular}
		\end{table}
		
		\begin{table}[htbp]
			\centering
			\renewcommand{\arraystretch}{1.2}
			\caption{Flocks model with $N=500$: MSE \eqref{MSEdef} and CPU time per filtering step
				versus the observed proportion $\al$. Mean $\pm$ one standard deviation over $M=20$
				runs.}
			\label{tab:flockalpha}
			\begin{tabular}{ccc}
				\hline
				$\al$ & MSE ($\times10^{-3}$) & CPU/step (ms) \\
				\hline
				0.05 & $14.0 \pm 2.6$ & 2.05 \\
				0.10 & $11.0 \pm 2.9$ & 2.07 \\
				0.20 & $5.43 \pm 0.69$ & 2.06 \\
				0.30 & $4.07 \pm 0.55$ & 2.07 \\
				0.50 & $2.29 \pm 0.22$ & 2.06 \\
				\hline
			\end{tabular}
		\end{table}

To place the mean-field filter in perspective, the configuration of
\tabref{tab:flockN} with $N=1000$ and $\al=0.20$ was also examined with the two standard
high-dimensional filters, EKF and PF, in which only the cost per filtering step is reported. As shown in \tabref{tab:flock3alg}, our proposed MFYYF is about $6.5\times10^{2}$ times faster per step than the EKF
and about $10^{3}$ times faster than the particle filter.

\begin{table}[htbp]
	\centering
	\renewcommand{\arraystretch}{1.2}
	\caption{Flocks model \eqref{UVE} with $N=1000$, $\al=0.20$ and $T=20$: comparison of the
		MFYYF with EKF and PF.}
	\label{tab:flock3alg}
	\begin{tabular}{lc}
		\hline
		Method & CPU/step  \\
		\hline
		MFYYF               & $2.05$~ms  \\
		EKF ($3N=3000$)        & $1.33$~s   \\
		PF ($500$ particles)       & $2.03$~s   \\
		\hline
	\end{tabular}
\end{table}

        \section{Conclusion}\label{sec6}
		
		This paper introduced a numerical algorithm, the MFYYF, which is shown both analytically and numerically as  capable of  solving ultra-high-dimensional NLF  problems in real time. Combing the  online and offline method introduced by Yau-Yau   with   mean-field approximation, the proposed approach first reformulates a NLF problem  as a sequence  of local Cauchy problems for the FKE \eqref{FKE}, and then produce approximate solutions to  FKE  by solving the associated  effective low-dimensional equation \eqref{MFE}. The main condition is that the system admits the homogeneous structure as in \eqref{fCond}. The computational complexity of MFYYF is independent of the system dimension. Explicit error estimates are found to quantify the relative entropy between the exact FKE solution and the approximate mean-field solution, which, in turn, bounds their $L^1$-distance. The analytical results demonstrate the algorithm's capability to avoid CoD while maintaining high accuracy. Numerical experiments validate  the theoretical findings.
		
		On the theoretical side, it remains a promising direction for further research to extend this framework  	to general time-varying systems of the form \eqref{11}.
		On the applied side, one could address further concrete NLF problems in complex high-dimensional systems and explore adaptive strategies in such scenarios as  signal processing, stochastic control, and modeling in life science. 

		
		\bibliography{NLF_MF_IEEE}

@InCollection{JW,
  author    = {Jabin, Pierre-Emmanuel and Wang, Zhenfu},
  booktitle = {Active Particles, Volume 1},
  publisher = {Springer International Publishing},
  title     = {Mean Field Limit for Stochastic Particle Systems},
  year      = {2017},
  isbn      = {9783319499963},
  pages     = {379--402},
  doi       = {10.1007/978-3-319-49996-3_10},
  issn      = {2164-3725},
}

@InCollection{Mel,
  author    = {Méléard, Sylvie},
  booktitle = {Probabilistic Models for Nonlinear Partial Differential Equations},
  publisher = {Springer Berlin Heidelberg},
  title     = {Asymptotic behaviour of some interacting particle systems; McKean-Vlasov and Boltzmann models},
  year      = {1996},
  isbn      = {9783540685135},
  pages     = {42--95},
  doi       = {10.1007/bfb0093177},
  issn      = {1617-9692},
}

@InCollection{Szn,
  author    = {Sznitman, Alain-Sol},
  booktitle = {Ecole d’Eté de Probabilités de Saint-Flour XIX — 1989},
  publisher = {Springer Berlin Heidelberg},
  title     = {Topics in propagation of chaos},
  year      = {1991},
  isbn      = {9783540463191},
  pages     = {165--251},
  doi       = {10.1007/bfb0085169},
  issn      = {1617-9692},
}

@article{yau2025improved,
	author       = {Yau, Shing-Tung and Niu, Yi-Shuai},
	title        = {An improved Yau-Yau algorithm for high dimensional nonlinear filtering problems},
	journal      = {Pure and Applied Mathematics Quarterly},
	volume       = {21},
	number       = {6},
	pages        = {2369--2423},
	year         = {2025},
	doi          = {10.4310/PAMQ.251222233358},
	url          = {https://doi.org/10.4310/PAMQ.251222233358}
}

@Article{LY,
  author        = {Luo, Xue and Yau, Stephen S. -T.},
  journal       = {IEEE Trans. Automat. Control, vol. 58, no. 10, 2563-2578, 2013},
  title         = {Complete Real Time Solution of the General Nonlinear Filtering Problem without Memory},
  year          = {2012},
  issn          = {1558-2523},
  month         = oct,
  number        = {10},
  pages         = {2563--2578},
  volume        = {58},
  archiveprefix = {arXiv},
  comment       = {This paper has conditions on f and h and an intro to the method (PF etc)},
  copyright     = {arXiv.org perpetual, non-exclusive license},
  date          = {2012-08-04},
  doi           = {10.1109/tac.2013.2264552},
  eprint        = {1208.0962},
  primaryclass  = {math.OC},
  publisher     = {Institute of Electrical and Electronics Engineers (IEEE)},
}

@Article{LYa,
  author        = {Luo, Xue and Yau, Stephen S. -T.},
  journal       = {SIAM J. Numer. Anal., 51(6), 3186-3212, 2013},
  title         = {Hermite spectral method with hyperbolic cross approximations to high-dimensional parabolic PDEs},
  year          = {2013},
  issn          = {1095-7170},
  month         = jan,
  number        = {6},
  pages         = {3186--3212},
  volume        = {51},
  archiveprefix = {arXiv},
  copyright     = {arXiv.org perpetual, non-exclusive license},
  date          = {2013-06-13},
  doi           = {10.1137/120896931},
  eprint        = {1306.3207},
  primaryclass  = {math.NA},
  publisher     = {Society for Industrial & Applied Mathematics (SIAM)},
}

@Article{LYb,
  author        = {Luo, Xue and Yau, Stephen S. -T.},
  journal       = {IEEE Trans. Automat. Control, vol. 58, no. 10, 2495-2507, 2013},
  title         = {Hermite spectral method to 1D forward Kolmogorov equation and its application to nonlinear filtering problems},
  year          = {2013},
  issn          = {1558-2523},
  month         = oct,
  number        = {10},
  pages         = {2495--2507},
  volume        = {58},
  archiveprefix = {arXiv},
  copyright     = {arXiv.org perpetual, non-exclusive license},
  date          = {2013-01-08},
  doi           = {10.1109/tac.2013.2259975},
  eprint        = {1301.1403},
  primaryclass  = {math.OC},
  publisher     = {Institute of Electrical and Electronics Engineers (IEEE)},
}

@Article{YY,
  author    = {Yau, Shing-Tung and Yau, Stephen S.-T.},
  journal   = {SIAM Journal on Control and Optimization},
  title     = {Real Time Solution of the Nonlinear Filtering Problem without Memory II},
  year      = {2008},
  issn      = {1095-7138},
  month     = jan,
  number    = {1},
  pages     = {163--195},
  volume    = {47},
  doi       = {10.1137/050648353},
  publisher = {Society for Industrial & Applied Mathematics (SIAM)},
}

@Article{YYa,
  author    = {Yau, Shing-Tung and Yau, Stephen S.-T.},
  journal   = {Mathematical Research Letters},
  title     = {Real time solution of nonlinear filtering problem without memory I},
  year      = {2000},
  issn      = {1945-001X},
  number    = {6},
  pages     = {671--693},
  volume    = {7},
  doi       = {10.4310/mrl.2000.v7.n6.a2},
  publisher = {International Press of Boston},
}

@Article{DLY,
  author    = {Dong, Wenhui and Luo, Xue and Yau, Stephen S.-T.},
  journal   = {IEEE Transactions on Automatic Control},
  title     = {Solving Nonlinear Filtering Problems in Real Time by Legendre Galerkin Spectral Method},
  year      = {2021},
  issn      = {2334-3303},
  month     = apr,
  number    = {4},
  pages     = {1559--1572},
  volume    = {66},
  doi       = {10.1109/tac.2020.3002979},
  publisher = {Institute of Electrical and Electronics Engineers (IEEE)},
}

@Article{WLYZ,
  author    = {Wang, Zhongjian and Luo, Xue and Yau, Stephen S.-T. and Zhang, Zhiwen},
  journal   = {IEEE Transactions on Automatic Control},
  title     = {Proper Orthogonal Decomposition Method to Nonlinear Filtering Problems in Medium-High Dimension},
  year      = {2020},
  issn      = {2334-3303},
  month     = apr,
  number    = {4},
  pages     = {1613--1624},
  volume    = {65},
  doi       = {10.1109/tac.2019.2927322},
  publisher = {Institute of Electrical and Electronics Engineers (IEEE)},
}

@InCollection{DM,
  author    = {Davis, M. H. A. and Marcus, Steven I.},
  booktitle = {Stochastic Systems: The Mathematics of Filtering and Identification and Applications},
  publisher = {Springer Netherlands},
  title     = {An Introduction to Nonlinear Filtering},
  year      = {1981},
  isbn      = {9789400985469},
  pages     = {53--75},
  doi       = {10.1007/978-94-009-8546-9_4},
}

@Book{YCJ+a,
  author    = {Yau, Stephen S.-T. and Chen, Xiuqiong and Jiao, Xiaopei and Kang, Jiayi and Sun, Zeju and Tao, Yangtianze},
  publisher = {Springer Nature Switzerland},
  title     = {Principles of Nonlinear Filtering Theory},
  year      = {2024},
  isbn      = {9783031776847},
  doi       = {10.1007/978-3-031-77684-7},
  issn      = {1431-1550},
  journal   = {Algorithms and Computation in Mathematics},
}

@Article{YLY,
  author    = {Yueh, Mei-Heng and Lin, Wen-Wei and Yau, Shing-Tung},
  journal   = {Communications in Information and Systems},
  title     = {An efficient algorithm of Yau-Yau method for solving nonlinear filtering problems},
  year      = {2014},
  issn      = {2163-4548},
  number    = {2},
  pages     = {111--134},
  volume    = {14},
  doi       = {10.4310/cis.2014.v14.n2.a3},
  publisher = {International Press of Boston},
}

@Article{CSTY,
  author    = {Chen, Xiuqiong and Sun, Zeju and Tao, Yangtianze and Yau, Stephen S.-T.},
  journal   = {IEEE Transactions on Automatic Control},
  title     = {A Uniform Framework of Yau–Yau Algorithm Based on Deep Learning With the Capability of Overcoming the Curse of Dimensionality},
  year      = {2025},
  issn      = {2334-3303},
  month     = jan,
  number    = {1},
  pages     = {339--354},
  volume    = {70},
  doi       = {10.1109/tac.2024.3424628},
  publisher = {Institute of Electrical and Electronics Engineers (IEEE)},
}

@Article{FHM,
  author    = {Fournier, Nicolas and Hauray, Maxime and Mischler, Stéphane},
  journal   = {Journal of the European Mathematical Society},
  title     = {Propagation of chaos for the 2D viscous vortex model},
  year      = {2014},
  issn      = {1435-9863},
  month     = aug,
  number    = {7},
  pages     = {1423--1466},
  volume    = {16},
  doi       = {10.4171/jems/465},
  publisher = {European Mathematical Society - EMS - Publishing House GmbH},
}

@Article{LD,
  author    = {Li, Xiaochen and Du, Kai},
  journal   = {Chinese Annals of Mathematics, Series B},
  title     = {Sequential Propagation of Chaos for Mean-Field BSDE Systems},
  year      = {2024},
  issn      = {1860-6261},
  month     = jan,
  number    = {1},
  pages     = {11--40},
  volume    = {45},
  doi       = {10.1007/s11401-024-0002-z},
  publisher = {Springer Science and Business Media LLC},
}

@Article{LWYZ,
  author        = {Li, Sijing and Wang, Zhongjian and Yau, Stephen S. T. and Zhang, Zhiwen},
  journal       = {IEEE Transactions on Automatic Control},
  title         = {Solving high-dimensional nonlinear filtering problems using a tensor train decomposition method},
  year          = {2022},
  issn          = {0018-9286},
  month         = aug,
  pages         = {1-8},
  archiveprefix = {arXiv},
  copyright     = {arXiv.org perpetual, non-exclusive license},
  doi           = {10.1109/tac.2022.3223319},
  eprint        = {1908.04010},
  primaryclass  = {math.NA},
  publisher     = {arXiv},
}

@Article{YYb,
  author    = {Yau, Shing-Tung and Yau, Stephen S.-T},
  journal   = {Asian Journal of Mathematics},
  title     = {Existence and decay estimates for time dependent parabolic equation with application to {Duncan–Mortensen–Zakai} equation},
  year      = {1998},
  issn      = {1945-0036},
  number    = {4},
  pages     = {1079--1150},
  volume    = {2},
  doi       = {10.4310/ajm.1998.v2.n4.a17},
  publisher = {International Press of Boston},
}

@Book{BC,
  author    = {Bain, Alan and Crisan, Dan},
  publisher = {Springer New York},
  title     = {Fundamentals of Stochastic Filtering},
  year      = {2009},
  isbn      = {9780387768960},
  doi       = {10.1007/978-0-387-76896-0},
  issn      = {0172-4568},
  journal   = {Stochastic Modelling and Applied Probability},
}

@Article{CD,
  author        = {Chaintron, Louis-Pierre and Diez, Antoine},
  journal       = {Kinetic and Related Models},
  title         = {Propagation of chaos: a review of models, methods and applications. II. Applications},
  year          = {2021},
  issn          = {1937-5077},
  month         = jun,
  number        = {6},
  pages         = {1017},
  volume        = {15},
  archiveprefix = {arXiv},
  copyright     = {Creative Commons Attribution Non Commercial Share Alike 4.0 International},
  doi           = {10.3934/krm.2022018},
  eprint        = {2106.14812},
  primaryclass  = {math.PR},
  publisher     = {American Institute of Mathematical Sciences (AIMS)},
}

@Article{BGP,
  author        = {Bertini, Lorenzo and Giacomin, Giambattista and Poquet, Christophe},
  journal       = {Probability Theory and Related Fields},
  title         = {Synchronization and random long time dynamics for mean-field plane rotators},
  year          = {2014},
  issn          = {0178-8051},
  month         = sep,
  number        = {3-4},
  pages         = {593-653},
  volume        = {160},
  archiveprefix = {arXiv},
  comment       = {this paper contains formula for the equilibrium state},
  copyright     = {arXiv.org perpetual, non-exclusive license},
  doi           = {10.1007/s00440-013-0536-6},
  eprint        = {1209.4537},
  primaryclass  = {math.PR},
  publisher     = {Springer Science and Business Media LLC},
}

@Article{BGPa,
  author        = {Bertini, Lorenzo and Giacomin, Giambattista and Pakdaman, Khashayar},
  journal       = {Journal of Statistical Physics},
  title         = {Dynamical aspects of mean field plane rotators and the Kuramoto model},
  year          = {2009},
  issn          = {1572-9613},
  month         = dec,
  number        = {1–3},
  pages         = {270--290},
  volume        = {138},
  archiveprefix = {arXiv},
  copyright     = {arXiv.org perpetual, non-exclusive license},
  date          = {2009-11-08},
  doi           = {10.1007/s10955-009-9908-9},
  eprint        = {0911.1499},
  primaryclass  = {q-bio.NC},
  publisher     = {Springer Science and Business Media LLC},
}

@Article{SY,
  author    = {Sun, Zeju and Yau, Stephen Shing-Toung},
  journal   = {Automatica},
  title     = {Solving nonlinear filtering problems with correlated noise based on Hermite–Galerkin spectral method},
  year      = {2023},
  issn      = {0005-1098},
  month     = oct,
  pages     = {111176},
  volume    = {156},
  doi       = {10.1016/j.automatica.2023.111176},
  publisher = {Elsevier BV},
}

@Article{YLYa,
  author    = {Yueh, Mei-Heng and Lin, Wen-Wei and Yau, Shing-Tung},
  journal   = {Communications in Information and Systems},
  title     = {An efficient numerical method for solving high-dimensional nonlinear filtering problems},
  year      = {2014},
  issn      = {2163-4548},
  number    = {4},
  pages     = {243--262},
  volume    = {14},
  doi       = {10.4310/cis.2014.v14.n4.a2},
  publisher = {International Press of Boston},
}

@Article{SJY,
  author    = {Shi, Ji and Jiao, Xiaopei and Yau, Stephen S.-T.},
  journal   = {IEEE Transactions on Automatic Control},
  title     = {DGLG: A Novel Deep Generalized Legendre-Galerkin Approach To Optimal Filtering Problem},
  year      = {2024},
  issn      = {2334-3303},
  pages     = {1--8},
  doi       = {10.1109/tac.2024.3486650},
  publisher = {Institute of Electrical and Electronics Engineers (IEEE)},
}

@Article{ABPV+,
  author    = {Acebrón, Juan A. and Bonilla, L. L. and Pérez Vicente, Conrad J. and Ritort, Félix and Spigler, Renato},
  journal   = {Reviews of Modern Physics},
  title     = {The Kuramoto model: A simple paradigm for synchronization phenomena},
  year      = {2005},
  issn      = {1539-0756},
  month     = apr,
  number    = {1},
  pages     = {137--185},
  volume    = {77},
  doi       = {10.1103/revmodphys.77.137},
  publisher = {American Physical Society (APS)},
}

@Article{Hoe,
  author    = {Hoeffding, Wassily},
  journal   = {Journal of the American Statistical Association},
  title     = {Probability Inequalities for Sums of Bounded Random Variables},
  year      = {1963},
  issn      = {1537-274X},
  month     = Mar,
  number    = {301},
  pages     = {13--30},
  volume    = {58},
  doi       = {10.1080/01621459.1963.10500830},
  publisher = {Informa UK Limited},
}

@Article{DJL,
  author    = {Du, Kai and Jiang, Yifan and Li, Xiaochen},
  journal   = {Acta Mathematica Sinica, English Series},
  title     = {Sequential Propagation of Chaos},
  year      = {2026},
  issn      = {1439-7617},
  month     = Oct,
  number    = {10},
  pages     = {2425--2451},
  volume    = {42},
  doi       = {10.1007/s10114-026-4595-x},
  publisher = {Springer Science and Business Media LLC},
}

@Book{Tsy,
  author    = {Tsybakov, Alexandre B.},
  publisher = {Springer},
  title     = {Introduction to Nonparametric Estimation},
  year      = {2009},
  address   = {New York},
  isbn      = {9780387790527},
  series    = {Springer Series in Statistics},
  doi       = {10.1007/b13794},
  issn      = {0172-7397},
  journal   = {Springer Series in Statistics},
  pagetotal = {1214},
  ppn_gvk   = {1748933248},
}

	\end{document}